\documentclass[nohypdvips]{siamart190516}
\usepackage{amsmath,graphicx,amssymb,enumerate,bm,url}
\usepackage{mathrsfs}
\usepackage{appendix}
\usepackage[font=small]{caption}
\usepackage{subcaption}
\usepackage{algorithmicx}
\usepackage{algpseudocode}
\usepackage{tikz}
\usepackage{overpic}
\usepackage{booktabs}
\usepackage{array}
\usepackage{bookmark}
\usepackage{multirow}
\renewcommand{\arraystretch}{1.5} 
\allowdisplaybreaks

\def \i {{\mathrm{i}}}
\def \ri {{\rm i}}
\newsiamremark{remark}{Remark}
\newsiamremark{assumption}{Assumption}

\begin{document}
	
	\title{A wideband fast multipole method with error analysis for Helmholtz scattering in the half-plane}
	\author{Linfeng Xia\thanks{LCSM, Ministry of Education,  School of Mathematics and
			Statistics, Hunan Normal University, Changsha, Hunan 410081, P. R. China. The author acknowledges the financial support provided by the Foundation Sciences of Hunan Province (Grant No. 2024JC0006) and  the  NSFC (grant 12371394).}
			\and Panxing Wang\thanks{LCSM, Ministry of Education, School of Mathematics and
				Statistics, Hunan Normal University, Changsha, Hunan 410081, P. R. China.}
		\and Guidong Liu\thanks{School of Mathematics, Nanjing Audit University, Nanjing, 211815 P. R. China. The author acknowledges the support provided by Qing-Lan Project of Jiangsu Department of Education.}
		\and Bo Wang\thanks{Corresponding author, Institute of interdisciplinary Studies, Hunan Normal University, Changsha, Hunan 410081, P. R. China. The author acknowledges the financial support provided by NSFC (grant 12022104, 12371394). (\texttt{bowang@hunnu.edu.cn}).}}
	\maketitle
	
	\begin{abstract}
		This paper presents a wideband fast multipole method (WBFMM) to accelerate the boundary integral solver of high-frequency Helmholtz scattering problems in the half-plane. By leveraging the half-plane Green’s function to formulate the boundary integral equation, the impedance boundary condition is satisfied inherently, eliminating the need for additional unknowns or equations on the half-plane boundary. The integral equation is discretized using a lowest-order collocation method. To accelerate the generalized minimal residual (GMRES) iterative solver for the resulting dense linear system, a novel WBFMM is developed. This method combines the classical WBFMM for the free-space component with a newly designed WBFMM for the reaction component. The latter is constructed within the same hybrid framework as its free-space counterpart but incorporates new far-field expansions, shift and translation operators, and an efficient discrete complex image method (DCIM) for evaluating high-order Sommerfeld integrals. Exponential convergence of these expansions and operators is established based on the well-known line-image representation of the reaction component. Numerical examples demonstrate the accuracy and efficiency of the proposed algorithm across a wide frequency range.
	\end{abstract}
	
	
	
	\section{Introduction}
	Wave scattering in a half-plane provides a fundamental two-dimensional model of wave interactions with a planar boundary, motivated by applications in outdoor sound propagation over impedance ground~\cite{chandler1997impedance,attenborough2026prediction}, environmental noise reduction using acoustic barriers~\cite{romero2011analytical}, and near-ground electromagnetic propagation and scattering~\cite{sommerfeld1909ausbreitung,o2014efficient}. In these settings, reflections from the interface and its finite impedance can substantially modify the field, making accurate treatment of the boundary essential~\cite{chandler1997impedance,ochmann2004complex}. The impedance half-plane also provides a basic setting for developing numerical methods for more general layered media. Efficient representations of its Green's function have therefore attracted sustained interest, from hybrid image--Sommerfeld formulations~\cite{o2014efficient} to recent factorizations separating oscillatory phases from slowly varying amplitudes~\cite{lin2025explicit,lin2026factorization}. These physical applications and computational challenges motivate boundary integral formulations that incorporate the interface conditions through the Green's function~\cite{o2014efficient}, together with fast algorithms for their solution~\cite{cho2018heterogeneous,wang2019fast}.
	
	Although boundary integral formulations reduce the scattering problem to unknowns on the obstacle boundaries, their discretization produces dense matrices, making direct matrix-vector multiplication require $O(N^2)$ operations for $N$ unknowns.
	The fast multipole method (FMM), pioneered by Greengard and Rokhlin~\cite{greengard1987fast} and extended to two-dimensional Helmholtz scattering by Rokhlin~\cite{rokhlin1990rapid}, accelerates these products through hierarchical multipole and local expansions, enabling iterative solution without explicitly storing the dense matrix.
	For suitable source distributions and prescribed accuracy, the cost can be reduced to $O(N)$ in the low-frequency regime or $O(N\log N)$ in high-frequency formulations.
	To maintain efficiency and numerical stability across different frequency regimes and tree levels, WBFMMs combine partial-wave expansions for electrically small boxes with diagonalized far-field representations for electrically large boxes.
	Cheng et al. developed this hybrid strategy in two and three dimensions~\cite{crutchfield2006remarks,ChengH}, while Cho and Cai extended the two-dimensional formulation to complex wavenumbers~\cite{ChoHM}.
	Subsequent developments include a plane-wave formulation based on propagative and evanescent components~\cite{ChaillatS}, a diagonalization using scaled special functions and discrete Fourier transforms~\cite{meng2018wideband}, and a stable matrix version for the two-dimensional Helmholtz kernel~\cite{michelle2026stable}; related formulations stable across frequency regimes have also been developed for Maxwell's equations~\cite{EDarve}.
	Other important approaches exploit complementary forms of low-rank structure: directional multilevel algorithms use angularly restricted far-field interactions to handle highly oscillatory kernels~\cite{engquist2007directional}, while adaptive cross approximation constructs low-rank matrix blocks from selected entries for asymptotically smooth kernels~\cite{bebendorf2000approximation}.
	Hierarchical fast direct solvers further compress and factorize the discretized operator, offering efficient repeated solves for multiple right-hand sides, particularly for nonoscillatory or low-frequency problems~\cite{martinsson2005fast}.
	These developments provide powerful tools for free-space scattering, but adapting them to impedance half-plane problems requires efficient treatment of the additional reaction field and its Sommerfeld-integral representation while preserving accuracy and stability across frequency regimes.
	
	Addressing these reaction-field interactions has motivated FMM developments for layered media. Wang et al. developed methods for the three-dimensional Helmholtz equation~\cite{wang2019fast} and the linearized Poisson--Boltzmann equation in layered electrolyte-dielectric media~\cite{wang2021fast}. More recently, Yuan et al. formulated a layered-media FMM for Maxwell's equations using the magnetic vector potential under the Lorenz gauge~\cite{yuan2026fast}. Related analyses established exponential convergence of acoustic and electrostatic expansions~\cite{zhang2020exponential,zhang2023exponential}. These advances provide a foundation for treating interface effects, while extending the resulting algorithms across frequency regimes requires further attention to oscillatory reaction fields and frequency-dependent truncation errors. In particular, high-frequency scattering above an impedance boundary calls for stable expansion and translation operators together with efficient evaluation of Sommerfeld-type integrals. The impedance half-plane therefore provides a natural setting for developing a WBFMM and a starting point for extensions to more general layered media.
	
	In this article, we develop a WBFMM for Helmholtz scattering in the upper half-plane by combining the classical free-space WBFMM with a new WBFMM for the reaction field.
	For the reaction component, we derive new multipole and local expansions and the corresponding multipole-to-local (M2L) translation operator.
	Crucially, this operator retains the discrete convolution structure of its free-space counterpart, allowing fast fourier transform (FFT) acceleration of the truncated translation from $O(p^2)$ to $O(p\log p)$ operations, where $p$ is the truncation order.
	This structure enables a reaction-field WBFMM within the classical hybrid framework, using scaled partial-wave expansions at low frequencies and Fourier representations of the expansion coefficients at high frequencies.
	More importantly, we derive explicit truncation-error estimates for the reaction-field multipole and local expansions and their M2L translation using the line-image representation of the Green's function.
	Under the stated impedance and geometric separation assumptions, these estimates rigorously establish exponential convergence with respect to the truncation order, analogous to the free-space case.
	To evaluate the required high-order Sommerfeld integrals efficiently, we employ a three-stage discrete complex image method with a tailored integration contour.
	Numerical experiments demonstrate the accuracy and efficiency of the resulting boundary integral solver over a wide frequency range.
	
	The remainder of this paper is organized as follows. Section~2 presents the boundary integral formulation and its discretization for Helmholtz scattering in the half-plane. Section~3 describes the WBFMM and derives truncation-error estimates for the reaction-field components. Section~4 evaluates the accuracy and efficiency of the method through numerical examples, with particular emphasis on high-frequency problems. Section~5 summarizes the findings and outlines future work.
	
	\section{Boundary integral method for scattering problem in the half-plane}
	\subsection{Model problem}
\begin{figure}[htbp!]
		\centering
		\includegraphics[scale=0.13]{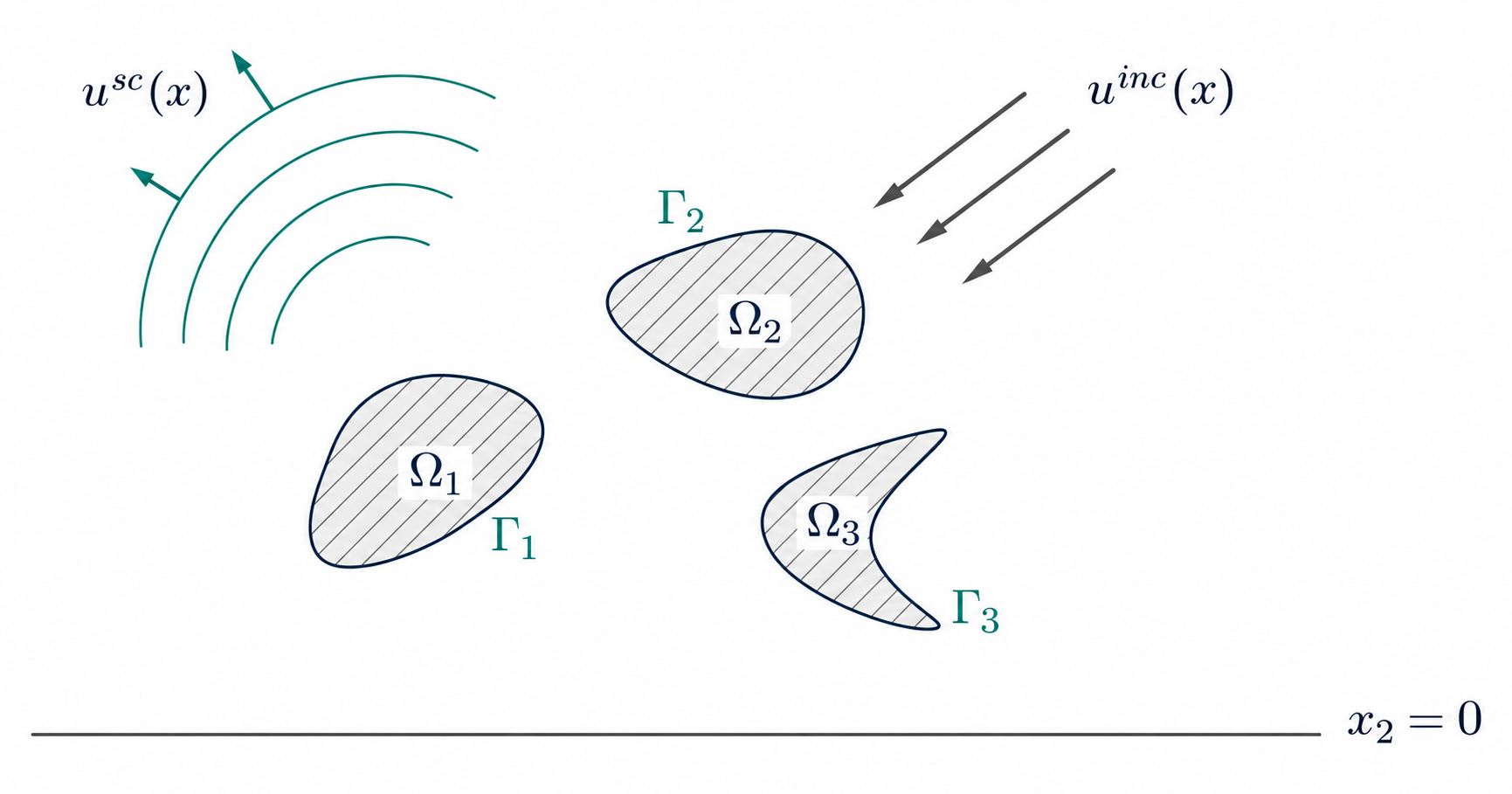}
		\caption{Configurations of the scattering problem in half-plane.}
		\label{scatterersconfigure}
		\vspace{-15pt}
	\end{figure}

	Let $\{\Omega_{i}\}_{i=1}^M$ be $M$ impenetrable scatterers randomly distributed in the upper half-plane $\mathbb R_+^2$ and $\{\Gamma_{i}\}_{i=1}^M$ define as the boundaries of the scatterers, respectively, see Fig. \ref{scatterersconfigure}. Denote by $\Omega=\bigcup_{i=1}^M\Omega_{i}$, the disconnected domain in the upper half-plane occupied by all the scatterers, and 
	$\Gamma = \bigcup_{i=1}^M\Gamma_{i}$ is the boundary of the disconnected domain.
	The time-harmonic acoustic wave propagating in this scenario satisfies the Helmholtz equation
	$$
	(\Delta+\kappa^2)u(\bm x)=0, \quad \bm x\in \mathbb{R}^{2}_{+}\backslash\overline{\Omega},
	$$
	where $u=u^{\rm sc}(\bm x)+u^{\rm inc}(\bm x)$ is the total field, $\kappa$ is the wave number. The incident wave $u^{\rm inc}(\bm x)$ is typically a plane wave given in the upper half-plane, i.e.,
	$$
	u^{\rm inc}(\bm x)=\displaystyle e^{\ri (\kappa_{1}x_1+\kappa_{2}x_2)},\quad x_2>0,
	$$
	where $(\kappa_{1}, \kappa_{2})$ is the propagating vector such that $\kappa_{2}<0$, and $\kappa_{1}^2+\kappa_{2}^2=\kappa^2$. 
	
	Impedance boundary condition
	$$
	\frac{\partial u}{\partial\bm n}-\ri \eta u=0,
	$$
	with a constant impedance parameter $\eta$ is imposed on the interface $x_2=0$, where $\bm n=(0,-1)$. For a mass-like impedance, $\eta = \omega m > 0$, while for a spring-like impedance, $\eta = -k_s/\omega$~\cite{chandler1997impedance,ochmann2004complex}, where $\omega$ is the angular frequency in the assumed time dependence $e^{-\ri\omega t}$ and $m$, $k_s$ are lumped mass and stiffness of the spring in a vibration problem. On the boundaries of the scatterers, the Dirichlet, Neumann or Robin boundary conditions could be imposed according to different  materials of the scatterers. For simplicity, we consider only the sound soft (Dirichlet) boundary condition,
	i.e, 
	$$
	u(\bm x)=0,\quad \bm x\in\Gamma.
	$$ 
	
	The reflection of a plane wave by the flat interface can be represented analytically as follows 
	$$
	u^b(\bm{x})=\frac{\kappa_2-\eta}{\kappa_2+\eta}e^{{\rm{i}}(\kappa_1x_1+\kappa_2x_2)}
	$$
	and is referred to as the background scattering. To isolate the contribution of the flat interface in the half-plane scattering problem, we decompose the scattered field into the background field and the field induced by the scatterers, i.e.,
	$$
	u(\bm{x})=u^s(\bm{x})+u^b(\bm{x})+u^{\rm inc}(\bm{x}),
	$$
	where $u^s(\bm{x})$ satisfies 
	\begin{equation} \label{PlaneWaveScatteringProblem}
		\begin{aligned}
			(\Delta+\kappa^2)u^s(\bm{x})&=0,
			&&\bm{x}\in\mathbb{R}^2_+\setminus\overline{\Omega},\\
			u^s(\bm{x})&=g(\bm{x}),
			&&\bm{x}\in\Gamma,\\
			\frac{\partial u^s(\bm{x})}{\partial\bm n}
			-{\rm i}\eta u^s(\bm{x})&=0,
			&&x_2=0,\\
			u^s(\bm{x})\; {\rm  is\; outgoing}&
			&&|\bm{x}|\rightarrow\infty,
		\end{aligned}
	\end{equation}
	with boundary data
	\begin{equation*}
		g(\bm{x})=-u^{\rm inc}(\bm{x})-u^b(\bm{x}),
		\qquad \bm{x}\in\Gamma .
	\end{equation*}
	Thus, the effective incident field consists of the superposition of the original incident field $u^{\rm inc}(\bm{x})$ and the background field $u^b(\bm{x})$.
	
	In the remainder of this paper, we develop a WBFMM to accelerate the boundary integral method for solving the scattering problem \eqref{PlaneWaveScatteringProblem} over a broad frequency range, from the subwavelength regime to frequencies corresponding to hundreds of wavelengths.

	\subsection{Boundary integral equation and piecewise constant collocation}
	We employ the half-plane Green's function \eqref{HSGreenfun} to derive a boundary integral equation (BIE) for the model problem \eqref{PlaneWaveScatteringProblem} and then apply the piecewise constant collocation discretization for numerical approximation.
	
	Let $\bm y=(y_1,y_2)$ be a source point in the upper half-plane, i.e., $y_2>0$. The half-plane Green's function $G_{\kappa}^{\eta}(\bm{x},\bm{y})$ satisfies
	\begin{equation*}
		(\Delta+\kappa^2)G_\kappa^\eta(\bm x,\bm y)=-\delta(\bm x,\bm y)\quad(x_2>0),
		\qquad
		(\partial_{\bm n}-\ri\eta)G_\kappa^\eta(\bm x,\bm y)=0\quad(x_2=0),
	\end{equation*}
	where $\bm{x}=(x_1,x_2)$ denotes the field point and $\delta(\bm{x},\bm{y})$ is the Dirac delta distribution.  It is well-known that the Green's function admits the decomposition
	\begin{equation}\label{HSGreenfun}
		G_{\kappa}^{\eta}(\bm{x},\bm{y})=\frac{{\rm i}}{4}H_0(\kappa|\bm{x}-\bm{y}|)+G^{\eta}(\bm{x},\bm{y}),
	\end{equation}
	where $H_{\nu}(\cdot)$ denotes the Hankel function of the first kind. The second term $G^{\eta}(\bm{x},\bm{y})$ represents the reaction field and is given by the following Sommerfeld integral
	\begin{equation}\label{reactioncomponent}
		G^{\eta}(\bm{x},\bm{y})
		=
		\frac{1}{4\pi}
		\int_{-\infty}^{\infty}
		\frac{
			e^{{\rm i}\lambda(x_1-y_1)
				-\sqrt{\lambda^2-\kappa^2}(x_2+y_2)}
		}
		{\sqrt{\lambda^2-\kappa^2}}
		\sigma_{\eta}(\lambda)
		\,{\rm d}\lambda ,
	\end{equation}
	where
	\begin{equation*}
		\sigma_{\eta}(\lambda)
		=
		\frac{\sqrt{\lambda^2-\kappa^2}+{\rm i}\eta}
		{\sqrt{\lambda^2-\kappa^2}-{\rm i}\eta}.
	\end{equation*}
	For real-valued $\kappa$, the Sommerfeld integral \eqref{reactioncomponent} contains branch points at $\lambda=\pm\kappa$ on the real axis due to the square-root term. Therefore, according to the limiting absorption principle, the integral is interpreted along the Sommerfeld integration path (SIP), as illustrated in Fig.~\ref{contourplot}.
	
	Using the potential theory with half-plane Green's function  $G^{\eta}_{\kappa}(\bm x, \bm y)$, the solution of \eqref{PlaneWaveScatteringProblem} has the combined single- and double-layer representation
	\begin{equation*}
		u^s(\bm y)=\int_\Gamma \frac{\partial{G_\kappa^\eta(\bm x,\bm y)}}{\partial{\bm\nu(\bm x)}}\,\phi(\bm x)\,\mathrm{d}s_{\bm x}-\ri\alpha\int_\Gamma G_\kappa^\eta(\bm x,\bm y)\,\phi(\bm x)\,\mathrm{d}s_{\bm x}, \quad \bm y\in\mathbb R^2_+\setminus\overline\Omega.
	\end{equation*}
	Here $\bm{\nu}(\bm{x})$ is the outward unit normal to the obstacle at the source point $\bm x$ and $\alpha\in\mathbb R\setminus\{0\}$ is the real coupling parameter. We adopt the standard choice $\alpha=\kappa$, frequenctly used in combined-potential formulations for Helmholtz scattering~\cite{betcke2011condition}. For optimized choices aimed at reducing the condition number in the classical free-space formulation, see~\cite{betcke2011condition,kress1983condition}. The density $\phi(\bm x)$ satisfies the boundary integral equation
	\begin{equation}\label{BoundaryIntergateEquation}
		\tfrac12\phi(\bm y)+\operatorname{p.v.}\!\int_\Gamma \frac{\partial{G_\kappa^\eta(\bm x,\bm y)}}{\partial{\bm\nu(\bm x)}}\,\phi(\bm x)\,\mathrm{d}s_{\bm x}-\ri\alpha\int_\Gamma G_\kappa^\eta(\bm x,\bm y)\,\phi(\bm x)\,\mathrm{d}s_{\bm x}
			=g(\bm y),\quad \bm y\in\Gamma,
	\end{equation}
	obtained by imposing the Dirichlet boundary condition on the exterior trace at $\Gamma$.
	
	For  the discretization of the integral equation in \eqref{BoundaryIntergateEquation}. The boundary $\Gamma$ is discretized into line segments as $\bigcup_{i=1}^{M}\bigcup_{j=1}^{N_{i}}\Gamma_{ij}$, for ease of notation, let $\bigcup_{i=1}^{M}\bigcup_{j=1}^{N_{i}}\Gamma_{ij}=\bigcup_{e=1}^{N}\Gamma_{e}$.
	In each line element $\Gamma_{e}$, we approximate the density function $\phi(\bm x)$ by a constant function $\phi_{e}$. Substituting into \eqref{BoundaryIntergateEquation} and approximating the boundaries by afore mentioned boundary mesh, we obtain the linear system
	\begin{equation}\label{linearSystem}
		\tfrac12\phi_i+\sum_{e=1}^N \phi_e\operatorname{p.v.}\!\int_{\Gamma_e}
		\frac{\partial G_\kappa^\eta(\bm x,\bm c_i)}{\partial\bm\nu(\bm x)}\,\mathrm{d}s_{\bm x}-\ri\alpha\sum_{e=1}^N \phi_e\int_{\Gamma_e}G_\kappa^\eta(\bm x,\bm c_i)\,\mathrm{d}s_{\bm x}=g(\bm c_i),
	\end{equation}
	for all $i=1,\ldots,N$, where the collocation point $\bm c_{ i}$ is set to be the center of the element $\Gamma_{ i}$.
	It can be written as a matrix formulation
	\begin{equation}\label{EquationSet}
		\mathbb K \boldsymbol{\Phi}=\mathbf{b},
	\end{equation}
	where $\mathbb{K}=(K_{ie})_{N\times N}$ with the entries given by
	\begin{equation}\label{matrixelmentsexpression}
		K_{ie}=\tfrac12\delta_{ie}+\int_{\Gamma_e}\left[\frac{\partial G_\kappa^\eta(\bm x,\bm c_i)}{\partial\bm\nu(\bm x)}-\ri\alpha G_\kappa^\eta(\bm x,\bm c_i)\right]\,\mathrm{d}s,
	\end{equation}
	and $\boldsymbol{\Phi}=[\phi_1, \phi_2,\cdots, \phi_N]^{\rm T}$, $\mathbf{b}=[g(\bm c_1), g(\bm c_2),\cdots, g(\bm c_N)]^{\rm T}$. Here $\delta_{ie}$ is the Kronecker delta.
	
	The numerical approximation for the boundary integrals in \eqref{matrixelmentsexpression} is mainly based on the midpoint quadrature rule. For the diagonal entries $K_{ii},  i=1, 2, \cdots, N$, we have $G_{\kappa}(\bm x,\bm c_{i})$ weakly singular at $\bm x=\bm c_{i}$ and $G^{\eta}(\boldsymbol{x},\bm c_{i})$ smooth in the element $\Gamma_{i}$.
	The free-space double-layer self integral is zero because the source-to-target vector is tangent to the straight panel $\Gamma_i$ and hence has zero normal projection.
	Using the asymptotic behavior
	\[H_0(z) \sim 1 + \frac{2i}{\pi} \left( \ln\frac{z}{2} + \gamma\right), \quad z \to 0,\]
	to extract the weakly singular part explicitly from $G_{\kappa}(\bm x,\bm c_{i})$ and apply midpoint quadrature rule to the regular remainder, we obtain approximation
	\begin{equation*}
		K_{ii}\approx\tfrac12-\ri\alpha I_i^s+\left[\frac{\partial G^\eta(\bm{c}_i,\bm c_i)}{\partial\bm\nu}-\ri\alpha G^\eta(\bm{c}_i,\bm c_i)\right]|\Gamma_i|,
	\end{equation*}
	where 
	\begin{equation*}
		I_{i}^s = \left[\frac{\ri}{4}-\frac{1}{2\pi}\left(\gamma + \ln{\frac{\kappa|\Gamma_{i}|}{4}}-1\right)\right] |\Gamma_{ i}|
	\end{equation*}
	is a standard approximation of the weakly singular integral resulted from the free space part $G_{\kappa}$, \(\gamma\) denotes the Euler constant.
	For all off-diagonal entries, the integrand is regular and we are able to use the midpoint quadrature rule for approximation. In summary, we have approximations
	\begin{equation}\label{matrixelmemts}
		K_{ie}\approx
		\begin{cases}
			\tfrac12-\ri\alpha I_i^s+\left[\frac{\partial G^\eta(\bm{c}_i,\bm c_i)}{\partial\bm\nu}-\ri\alpha G^\eta(\bm{c}_i,\bm c_i)\right]|\Gamma_i|,\qquad&e = i\\
			\left[\frac{\partial G^\eta_{\kappa}(\bm{c}_e,\bm c_i)}{\partial\bm\nu}-\ri\alpha G^\eta_{\kappa}(\bm{c}_e,\bm c_i)\right]|\Gamma_e|,\qquad &e\ne i.
		\end{cases}
	\end{equation}

	According to \eqref{matrixelmentsexpression} and \eqref{matrixelmemts}, the coefficient matrix \(\mathbb{K}\) is a nonsymmetric dense matrix. Consequently, Krylov subspace iterative methods including GMRES, BiCG, are more preferable in solving large scale problems. In the iterative solver, the core computational task involves computing the matrix-vector product \(\boldsymbol{\Phi}^{(k+1)} = \mathbb{K}\boldsymbol{\Phi}^{(k)}\) at each iteration \(k\).
	The approximation in \eqref{matrixelmemts} implies that each component \({\phi}_{i}^{(k+1)}\) of the resultant vector $\boldsymbol{\Phi}^{(k+1)}$ is numerically computed as follows
	\begin{equation}\label{Llayerscomponent}
		\phi_i^{(k+1)}\approx\Psi_i^f+\Psi_i^r+\left(\tfrac12-\ri\alpha I_i^s\right)\phi_i^{(k)},
	\end{equation}
	where  
	\begin{align*}
		&\Psi_i^f=\frac{{\rm i}}{4}\sum_{e\ne i}\phi_e^{(k)}|\Gamma_e| \left[\frac{\partial H_0(\kappa|\bm{c}_e-\bm c_i|)}{\partial\bm\nu}-\ri\alpha H_0(\kappa|\bm{c}_e-\bm c_i|)\right],\\
		&\Psi_i^r=\sum_{e=1}^N \phi_e^{(k)}|\Gamma_e| \left[\frac{\partial G^\eta(\bm{c}_e,\bm c_i)}{\partial\bm\nu}-\ri\alpha G^\eta(\bm{c}_e,\bm c_i)\right].
	\end{align*}
	Direct computation incurs \(\mathcal{O}(N^2)\) cost for each iteration. Therefore, fast algorithm is required for solving large-scale problems.
	
	\section{Wideband fast multipole method in the half-plane}
	In this section, we present a wideband fast multipole method, which will be used to accelerate matrix-vector products $\boldsymbol{\Phi}^{(k+1)}=\mathbb{K}\boldsymbol{\Phi}^{(k)}$ within the matrix-free iterative solver for the dense linear system \eqref{EquationSet}. According to the formulation \eqref{Llayerscomponent}, efficient computation reduces to accelerating the evaluation $\{{\Psi}_{i}^{f}\}_{i=1}^{N}$ and $\{{\Psi}_{i}^{r}\}_{i=1}^{N}$ separately. This technique reduces the computational cost per iteration to $\mathcal{O}(N\log N)$.

	A WBFMM based on Graf's addition theorem, FMM hierarchical tree structure and FFT for the M2L translation in the high frequency regime has been proposed for the free space component $\{{\Psi}_{i}^{f}\}_{i=1}^{N}$ (cf.~\cite{crutchfield2006remarks}). We shall develop a fast algorithm  for the reaction component $\{{\Psi}_{i}^{r}\}_{i=1}^{N}$. For the integrity of the algorithm, we first briefly review the well-known WBFMM for the free space component. 
	
	\subsection{WBFMM for the free space component}
	Consider the $N$-body problem:
	\begin{equation}\label{FreeComponent}
		\Phi^f(\bm{y}_{j})=\sum_{i=1}^{N}q_{i}H_{0}\big(\kappa|\bm{x}_{i}-\bm{y}_{j}|\big),\quad j=1,2,\cdots,N,
	\end{equation}
	where $(\bm{x}_{i},q_{i})$ are wave sources, $\bm y_j$ are field points. The sources are assumed to be randomly distributed in a unit square and the wave number $\kappa$ is allowed to be a real number in $[0.1, 1.0e+5]$ to cover a wide frequency regime.  
	
	The basic computational structure of the WBFMM is the same as that of  the FMM for the low frequency problems, and can be summarized as follows (for more detail, see~\cite{crutchfield2006remarks}). 
	\begin{itemize}
		\item[Step 1] {\bf The construction of the hierarchical tree structure.} Find the smallest square which encloses all the points $\{\bm x_i, \bm y_j\}_{i,j=1}^N$, and then constructs a hierarchical subdivision of that square, in which it is divided into four boxes of equal size (also squares), the subdivision process continuing recursively until the lowest-level boxes have O(1) points in them. The four squares into which a square is divided are termed its ‘‘children’’, and it their ‘‘parent’’. 
		
		\item[Step 2] {\bf Generate and aggregate:} For each square, a far-field expansion is constructed, which represents the field due to the sources in that square, at distances more than its own length away from it. The far-field expansion for each childless (i.e. lowest-level) square is calculated from
		the sources in that square; the far field expansion for each parent square is calculated from the far-field expansions of its children. 
		
		\item[Step 3] {\bf Translate:} The far field expansions produced in Step 2 are used to calculate a “local expansion” for
		each square, which represents fields in that square due to sources more than a square-size away; the far field expansion for each square contributes to the local expansion on each of the (at most 27) squares which are not adjacent to it, but whose parents are adjacent to its parent. This set of squares is referred to as its “interaction list”.
		
		\item[Step 4] {\bf Disaggregate:} Local expansions on higher-level squares are converted
		into local expansions on their children and added to those children’s existing local
		expansions (from the process stage); then the local expansion on each childless square is evaluated to yield the field at points inside that square. 
	\end{itemize}
	The above four-steps calculates the sums in \eqref{FreeComponent} for all $i$ and 
	$j$ except those where the points $\bm x_i$ and $\bm y_j$ are inside the same childless square, or inside adjacent childless squares; those remaining parts of the sums  are calculated directly, as a separate step.
	\begin{figure}[htbp!]
		\centering
		\includegraphics[width=0.6\textwidth]{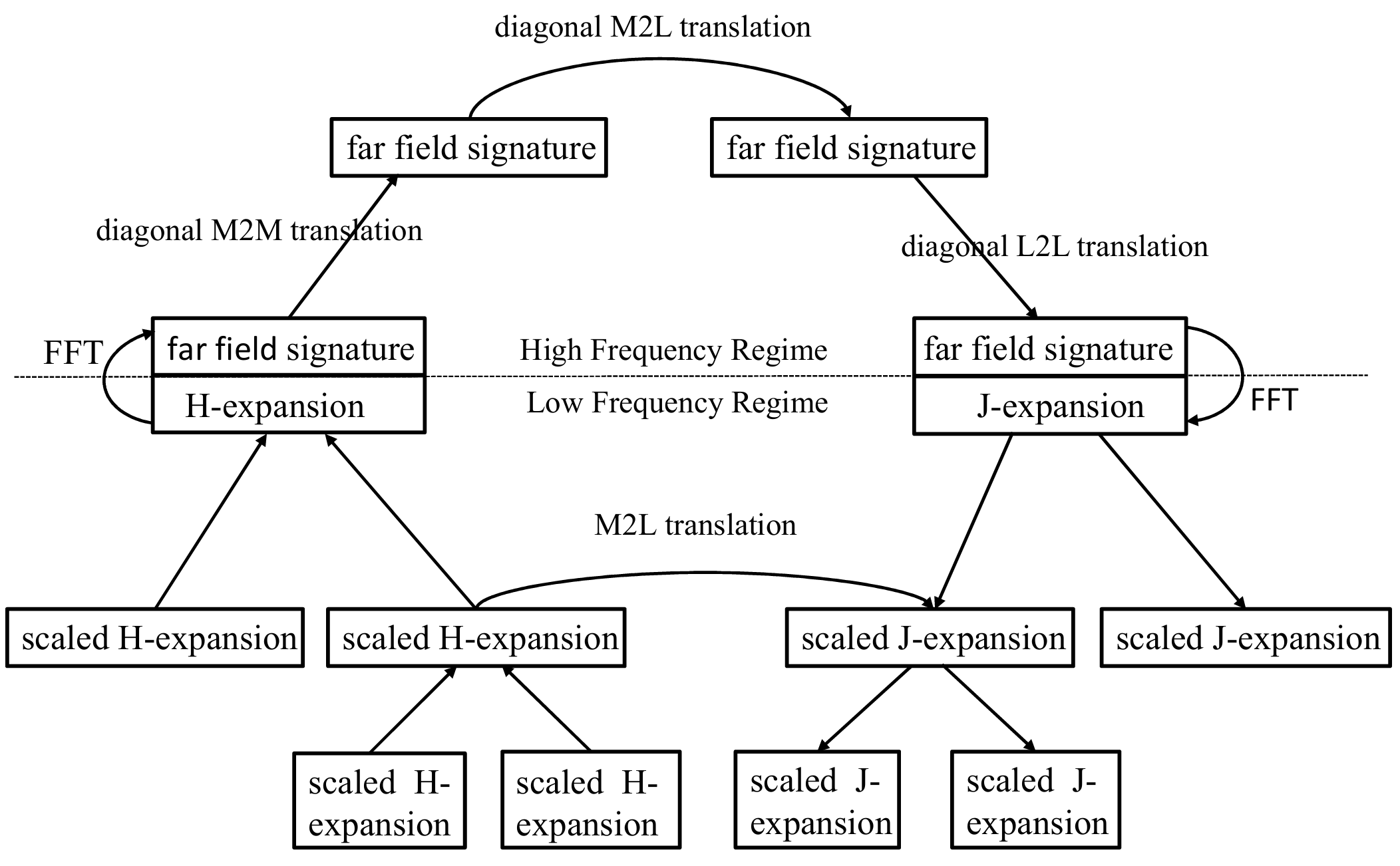}
		\caption{WBFMM flow chart}
		\label{WBFMM flow chart}
		\vspace{-20pt}
	\end{figure}
	If $\kappa$ is sufficiently large, the computation \eqref{FreeComponent} can be performed efficiently using the FMM based on the diagonal forms of translation operators introduced in~\cite{rokhlin1990rapid}. The CPU time of that algorithm is $O(N \log N)$; it is
	often referred to as the high-frequency FMM, since it breaks down if the problem
	to be solved has considerable “sub-wavelength structure” — that is, in the case
	that many of the points $\{x_k\}$ reside in a region a wavelength or smaller in size (the wavelength being equal to $\frac{2\pi}{\kappa}$). In the low-frequency regime, the partial-wave expansions with suitable scaling factors can be applied for efficient computation. Therefore, the WBFMM is proposed based on ‘‘hybrid’’ schemes. The scaled multipole and local expansion coefficients in $\{\overline M_m(\bm x_c), \overline L_m(\bm x_l)\}_{|m|=0}^p$ and the discrete Fourier transforms of the (zero-padded) multipole/local expansion coefficients $\{M_m(\bm x_c), L_m(\bm x_l)\}_{|m|=0}^p$, which are generally referred to as the far-field signatures, are used in low and high frequency regimes, respectively. At a selected level in the hierarchical tree structure, one should switch the far-field representations, stop using the diagonal form, and carry out all finer level translations using the scaled formulas \eqref{m2m}-\eqref{l2l}. A reasonable choice is to switch when the square is 8 wavelengths in size. This setting allows for twelve digit accuracy. For lower accuracy, one can switch at 4 or 2 wavelengths, for a slight improvement in CPU time. The flow of the WBFMM is shown in Fig.\ref{WBFMM flow chart}. We refer to~\cite{crutchfield2006remarks} for more details on the implementation.

	The  main mathematical technique used in the WBFMM is the far-field  approximation and their shifting and translation operators derived from the well-known Graf's addition theorem~\cite{olver2010nist}.
	\begin{theorem}\label{Th:theorem1}
		Let $\bm{x}, \bm{y}\in \mathbb R^2$ have polar coordinates $(\rho_{\bm{x}},\theta_{\bm{x}})$ and $(\rho_{\bm{y}},\theta_{\bm{y}})$, respectively. Then,
		\begin{equation*}\label{JnGrafAddition}
			J_{n}(\omega\rho_{\bm{x}-\bm{y}})e^{\ri n\theta_{\bm{x}-\bm{y}}}
			=\sum_{|m|=0}^{\infty}J_{n+m}(\omega\rho_{\bm{x}})e^{\ri(n+m)\theta_{\bm{x}}}
			J_{m}(\omega\rho_{\bm{y}})e^{-\ri m\theta_{\bm{y}}},
		\end{equation*}
		and
		\begin{equation*}
			\begin{split}
				H_{n}(\omega\rho_{\bm{x}-\bm{y}})e^{\ri n\theta_{\bm{x}-\bm{y}}}
				=\begin{cases}
					\displaystyle \sum_{|m|=0}^{\infty}H_{n+m}(\omega\rho_{\bm{x}})e^{\ri(n+m)\theta_{\bm{x}}}
					J_{m}(\omega\rho_{\bm{y}})e^{-\ri m\theta_{\bm{y}}},\;\;\rho_{\bm{x}}>\rho_{\bm{y}},\\
					\displaystyle \sum_{|m|=0}^{\infty}(-1)^{n}H_{n+m}(\omega\rho_{\bm{y}})e^{\ri(n+m)\theta_{\bm{y}}}
					J_{m}(\omega\rho_{\bm{x}})e^{-\ri m\theta_{\bm{x}}},\;\;\rho_{\bm{x}}<\rho_{\bm{y}},
				\end{cases}
			\end{split}    
		\end{equation*}
		where $J_{n}(z)$ is the cylindrical Bessel function of the first kind, $H_{n}(z)$ is the Hankel function of the first kind.
	\end{theorem}

	Let
	\begin{equation*}
		\Phi_{\bm{x}_{c}}^f(\bm{y}_j)=\sum_{\bm{x}_{i}\in B(\bm{x}_{c})}q_{i}H_{0}\big(\kappa|\bm{x}_{i}-\bm{y}_{j}|\big),
	\end{equation*}
	be the contribution of all sources in a square $B(\bm{x}_{c})$ centered at $\bm{x}_{c}$. For all $\bm y_j$ outside the circumscribed circle of $B(\bm x_c)$, The Graf's addition theorem~\ref{Th:theorem1} gives
	\begin{equation*}
		\begin{aligned}
			\Phi_{\bm{x}_{c}}^f(\bm{y}_j)
			=&\sum_{m=-\infty}^{\infty}\mathcal H^{+}_{m}(\kappa, \bm{y}_{j}-\bm{x}_{c})\sum_{\bm{x}_{i}\in B(\bm{x}_{c})}q_{i}\mathcal J^{-}_{m}(\kappa,\bm{x}_{i}-\bm{x}_{c}),
		\end{aligned}
	\end{equation*}
	where we use the notation 
	\begin{equation*}
		\mathcal J_n^{\pm}(\kappa, \bm x)=J_n(\kappa\rho_{\bm x})e^{\pm\ri n\theta_{\bm x}},\quad \mathcal H_n^{\pm}(\kappa,\bm x)=H_n(\kappa\rho_{\bm x})e^{\pm\ri n\theta_{\bm x}}.
	\end{equation*} 
	Let L denote the box width at the current level. Define the multipole coefficients and their scaled counter parts by
	\begin{equation}\label{mecoefficients}
		M_{m}(\bm{x}_{c})=\sum_{\bm{x}_{i}\in B(\bm{x}_{c})}q_{i}\mathcal J^{-}_{m}(\kappa, \bm{x}_{i}-\bm{x}_{c}),\quad \overline{M}_{m}(\bm{x}_{c})=M_{m}(\bm{x}_{c})H_m(\kappa L).
	\end{equation}
	Then we have the truncated multipole expansion  and its scaled version
	\begin{equation}\label{multipoleexpansion}
		\Phi_{\bm{x}_{c}}^f(\bm{y}_j)\approx\sum_{|m|=0}^{p}M_{m}(\bm{x}_{c})\mathcal H^{+}_{m}(\kappa, \bm{y}_{j}-\bm{x}_{c})=\sum_{|m|=0}^{p}\overline{M}_{m}(\bm{x}_{c})\frac{\mathcal H^{+}_{m}(\kappa, \bm{y}_{j}-\bm{x}_{c})}{H_m(\kappa L)},
	\end{equation}
	w.r.t source center $\bm x_c$.
	
	Similarly, suppose $\bm{y}_{j}$ is contained in a square $B(\bm x_l)$ with center denoted by $\bm{x}_{l}$ and $B(\bm x_c)$ is not a neighboring square of $B(\bm x_l)$. The Graf's addition theorem \ref{Th:theorem1} gives 
	\begin{equation*}
		\Phi_{\bm{x}_{c}}^f(\bm{y}_j)
		=\sum_{m=-\infty}^{\infty}\mathcal J^{-}_{m}(\kappa,\bm{y}_{j}-\bm{x}_{l})\sum_{\bm{x}_{i}\in B(\bm{x}_{c})}q_{i}\mathcal H^{+}_{m}(\kappa,\bm{x}_{i}-\bm{x}_{l}),\quad \bm{y}_j\in B(\bm{x}_l) .
	\end{equation*}
	Then, we have the truncated local expansion and its scaled version
	\begin{equation}\label{localexpansion}
		\Phi_{\bm{x}_{c}}^f(\bm{y}_j)\approx\sum_{|m|=0}^{p}L_{m}(\bm{x}_{l})\mathcal J^{+}_{m}(\kappa,\bm{y}_{j}-\bm{x}_{l})=\sum_{|m|=0}^{p}\overline{L}_{m}(\bm{x}_{l})H_m(\kappa L)\mathcal J^{+}_{m}(\kappa,\bm{y}_{j}-\bm{x}_{l}),
	\end{equation}
	w.r.t. target center $\bm x_l$,	where 
	\begin{equation*}
		{L}_{m}(\bm{x}_{l})=\sum_{\bm{x}_{i}\in B(\bm{x}_{c})}q_{i}\mathcal H^{-}_{m}(\kappa,\bm{x}_{i}-\bm{x}_{l}),\quad \overline{L}_{m}(\bm{x}_{l})=\frac{L_{m}(\bm{x}_{l})}{H_m(\kappa L)}.
	\end{equation*}
	It is worthy to point out that a scaling factor $H_m(\kappa L)$ is introduced to overcome the low frequency breakdown. 
	The multipole expansion is also referred  as ‘‘H-expansion’’ and the local expansion as ‘‘J-expansion’’.
	
	In the step 2 of the FMM, we go upward through the tree structure and the moments of the parent box centered at $\tilde{\bm{x}}_{c}$ will be calculated by applying multipole-to-multipole (M2M) shifting:
	\begin{equation}\label{m2m}
		{M}_{m}(\tilde{\bm{x}}_{c})=\sum_{k=-\infty}^{\infty}\mathcal J^{-}_{m-k}(\kappa, \bm{x}_{c}-\tilde{\bm{x}}_{c})M_{k}(\bm{x}_{c}).
	\end{equation}
	In step 3,  the M2L translation at the same tree level is
	\begin{equation}\label{m2l}
		{L}_{m}(\bm{x}_{l})=\sum_{k=-\infty}^{\infty}\mathcal H^+_{k-m}(\kappa,\bm{x}_{l}-\bm{x}_{c})M_{k}(\bm{x}_{c}).
	\end{equation}
    In step 4, we go downward through the tree structure, the moments of the child box centered at $\tilde{\bm{x}}_{l}$ will be calculated  from its parent centered at $\bm{x}_{l}$ by using the local-to-local (L2L) shifting:
	\begin{equation}\label{l2l}
		{L}_{m}(\tilde{\bm{x}}_{l})=\sum_{k=-\infty}^{\infty}\mathcal J^{-}_{m-k}(\kappa,\bm{x}_{l}-\tilde{\bm{x}}_{l})L_{k}(\bm{x}_{l}).
	\end{equation}
	These shifting and translation operators also suffer low frequency breakdown. Therefore, their scaled versions
	\begin{equation}\label{m2lscaled}
		\begin{split}
			\overline{M}_{m}(\tilde{\bm{x}}_{c})
			&=\sum_{k=-\infty}^{\infty}\frac{H_m(\kappa \overline{L})}{H_k(\kappa L)}\mathcal J^{-}_{m-k}(\kappa, \bm{x}_{c}-\tilde{\bm{x}}_{c})\overline{M}_{k}(\bm{x}_{c}),\\
			\overline{L}_{m}(\bm{x}_{l})
			&=\sum_{k=-\infty}^{\infty}\frac{(-1)^{m-k}\mathcal H^-_{m-k}(\kappa,\bm{x}_{l}-\bm{x}_{c})}{H_m(\kappa L)H_k(\kappa L)}\overline{M}_{k}(\bm{x}_{c}),\\
			\overline{L}_{m}(\tilde{\bm{x}}_{l})
			&=\sum_{k=-\infty}^{\infty}\frac{H_k(\kappa L)}{H_m(\kappa \overline{L})}\mathcal J_{m-k}^-(\kappa,\bm{x}_{l}-\tilde{\bm{x}}_{l})\overline{L}_{k}(\bm{x}_{l}),     
		\end{split}
	\end{equation}
	will be adopted in the low frequency regime. The derivation of all these formulations can be accomplished by using the Graf's addition theorem \ref{Th:theorem1}. We refer to the paper~\cite{rokhlin1990rapid} for more details. 
	
	Note that, the shifting and translation operators \eqref{m2m}-\eqref{l2l} are convolutions of two sequences, FFT with zero padding can be applied for efficient computation at cost $O(p\log p)$. In fact, the derivation in~\cite{rokhlin1990rapid} shows that the Fourier transform of $\{M_m(\bm x_c)\}_{|m|=0}^p$ and $\{L_m(\bm x_l)\}_{|m|=0}^p$ are the far-field signatures of the potential $\Phi_{\bm x_c}^f(\bm y)$ and has diagonal shifting and translation operators. This observation lies at the heart of
	the high-frequency FMM, since at high frequency regime the number of terms required in the far-field approximations \eqref{multipoleexpansion} and \eqref{localexpansion} grows linearly with the dimension of the square in wavelengths. It is well known, however, that the use of the FFT to perform \eqref{m2m}-\eqref{l2l} leads to numerical error in the case of small squares. This is also referred to as the low-frequency breakdown of the FMM and has been clearly reported in~\cite{crutchfield2006remarks}. Therefore, the scaled shifting and translation operators \eqref{m2lscaled} are used in the low frequency regime.

	Denote truncation errors of \eqref{multipoleexpansion},\eqref{localexpansion},\eqref{m2m},\eqref{m2l}  and \eqref{l2l} by
	\begin{equation}\label{errml}
		\begin{split}
			&\mathcal{R}_{p}^{M}(\bm{y}_j)=\sum_{|m|=p+1}^{\infty}M_{m}(\bm{x}_{c})\mathcal H^{+}_{m}(\kappa,\bm{y}_{j}-\bm{x}_{c}),\\
			&\mathcal{R}_{p}^{L}(\bm{y}_j)=\sum_{|m|=p+1}^{\infty}L_{m}(\bm{x}_{l})\mathcal J^{+}_{m}(\kappa,{\bm{y}_{j}-\bm{x}_{l}}),\\
			&\mathcal{R}_{p}^{MM}(\bm{y}_j)=\sum_{|m|=0}^{p}\sum_{|k|=p+1}^{\infty}{M}_{k}(\bm{x}_{c})\mathcal J^{-}_{m-k}(\kappa,{\bm{x}_{c}-\tilde{\bm{x}}_{c}})\mathcal H^{+}_{m}(\kappa,{\bm{y}_{j}-\tilde{\bm{x}}_{c}}),\\
			&\mathcal{R}_{p}^{ML}(\bm{y}_j)=\sum_{|m|=0}^{p}\sum_{|k|=p+1}^{\infty}M_{m}(\bm{x}_{c})\mathcal H^{+}_{m-k}(\kappa,\bm{x}_{l}-\bm{x}_{c})\mathcal J^{+}_{k}(\kappa,\bm{y}_{j}-\bm{x}_{l}),\\
			&\mathcal{R}_{p}^{LL}(\bm{y}_j)=\sum_{|m|=0}^{p}\sum_{|k|=p+1}^{\infty}L_m(\bm{x}_l)\mathcal J^{+}_{k}(\kappa ,\bm{y}_j-\tilde{\bm{x}}_l)\mathcal J^{-}_{k-m}(\kappa,\bm{x}_l-\tilde{\bm{x}}_l).
		\end{split}
	\end{equation}
	We have exponential convergence for all approximations used in the WBFMM as shown in the following theorems.
	\begin{theorem}[{\cite{meng2023explicit}}]
		Let $B(\bm  x_c)$ and $B(\bm  x_l)$ be two non-neighboring squares in  the FMM  tree with centers given by $\bm x_c$ and $\bm x_l$, $\{(\bm x_i,  q_i)\}$ be the source group in $B(\bm  x_c)$ and $\bm y_j$ be a point in $B(\bm  x_l)$. Denote by 
		$$\gamma_M=\sup\limits_{\bm  x_i\in B(\bm x_c)}\Big\{\frac{|\bm{x}_i-\bm{x}_{c}|}{|\bm{y}_{j}-\bm{x}_{c}|}\Big\},\quad\gamma_L=\sup\limits_{\bm  x_i\in B(\bm x_c)}\Big\{\frac{|\bm{y}_j-\bm{x}_{l}|}{|\bm{x}_{i}-\bm{x}_{l}|}\Big\}.$$ 
		For $p\geq\max\{\kappa|\bm{y}_{j}-\bm{x}_{c}|, \kappa|\bm{x}_{i}-\bm{x}_{l}|\}$, we have 
		\begin{equation}\label{freeMeLeestimates}
			\begin{aligned}
				|\mathcal{R}_{p}^{M}(\bm{y}_j)|&\leq\frac{2\sqrt{2}QC_{p+1}(\kappa\rho_{\bm{y}_{j}-\bm{x}_{c}})}{\pi(1-\gamma_{M})}\frac{\gamma_M^{p+1}}{p+1},\\
				|\mathcal{R}_{p}^{L}(\bm{y}_j)|&\leq\frac{2\sqrt{2}QC_{p+1}(\kappa\rho_{\bm{x}_{i}-\bm{x}_{l}})}{\pi(1-\gamma_L)}\frac{\gamma_L^{p+1}}{p+1},
			\end{aligned}
		\end{equation}
		where $Q=\sum_{\bm x_i\in B(\bm x_c)}|q_i|$
		denotes the total absolute source strength in the box $B(\bm x_c)$.
	\end{theorem}
	\begin{proof}
		The ME and LE truncation error bounds in \eqref{freeMeLeestimates} follow from a straightforward refinement of the proof presented in~\cite{meng2023explicit}.
	\end{proof}
	\begin{theorem}[{\cite{meng2023explicit}}]
		Let $B(\bm  x_c)$ and $B(\bm  x_l)$ be two  non-neighboring squares in  the FMM  tree with centers given by $\bm x_c$ and $\bm x_l$, $\{(\bm x_i,  q_i)\}$ be the source group in $B(\bm  x_c)$ and $\bm y_j$ be a point in $B(\bm  x_l)$.  Denote by 
		$$a=\sup\limits_{\bm x_i\in B(\bm x_c)}\{|\bm{x}_i-\bm{x}_{c}|\}, \quad b=\sup\limits_{\bm x_i\in B(\bm x_c)}\left\{\frac{|\bm{x}_i-\bm{x}_{c}|}{|\bm{x}_{l}-\bm{x}_{c}|}\right\},$$
		and
		\begin{equation*}
			\begin{split}
				&\gamma_{MM}=\sup_{\bm x_i\in B(\bm x_c)}\Big\{\frac{|\bm{x}_i-\bm{x}_{c}|}{|\bm{y}_{j}-\tilde{\bm{x}}_{c}|}\Big\},~\gamma_{LL}=\sup\limits_{\bm x_i\in B(\bm x_c)}\Big\{\frac{|\bm y_j-\tilde{\bm{x}}_{l}|}{|\bm{x}_{i}-\bm{x}_{l}|}\Big\},\\
				&\gamma_{ML}=\sup_{\bm x_i\in B(\bm x_c)}\Big\{\frac{|\bm{x}_{l}-\bm{y}_{j}|}{|\bm{x}_{l}-\bm{x}_{c}|}\Big\}.
			\end{split}
		\end{equation*}
		Then, the truncation error estimate of the translations in the FMM  are given by
		\begin{equation}\label{freeM2MM2LL2Lestimates}
			\begin{aligned}
				|\mathcal{R}_{p}^{MM}(\bm{y}_j)|&\leq\frac{4\sqrt{2}QC_p(\kappa \rho_{\bm{y}_{j}-\tilde{\bm{x}}_{c}})\kappa a}{\pi}\frac{\gamma_{MM}^{p}}{p}\sim\mathcal{O}\Big(\frac{\gamma_{MM}^{p}}{p}\Big),\\
				|\mathcal{R}_{p}^{ML}(\bm{y}_j)|&\leq\frac{12\sqrt{2}QC_{p+1}(\kappa\rho_{\bm{x}_{l}-\bm{x}_{c}})}{-\pi (3\ln \gamma_{ML}+2)}\frac{(\gamma_{ML}e^{\frac{3b}{2}})^{p}}{p}\sim\mathcal{O}\Big(\frac{(\gamma_{ML}e^{\frac{3b}{2}})^{p}}{p}\Big),\\	|\mathcal{R}_{p}^{LL}(\bm{y}_j)|&\leq\frac{4\sqrt{2}QC_p(\kappa\rho_{\bm{x}_{i}-\bm{x}_{l}})\kappa \rho_{\bm y_j-\tilde{\bm  x}_l}}{\pi}\frac{\gamma_{LL}^p}{p}\sim\mathcal{O}\Big(\frac{\gamma_{LL}^{p}}{p}\Big),
			\end{aligned}
		\end{equation}
		for $p\geq\max\{\kappa|\bm{y}_{j}-\tilde{\bm{x}}_{c}|+1,\kappa|\bm{x}_{l}-\bm{x}_{c}|,\kappa|\bm{x}_{i}-\bm{x}_{l}|+1\}$. 
	\end{theorem}
	
	\begin{figure}[htbp!]
		\centering
		\includegraphics[width=0.5\textwidth]{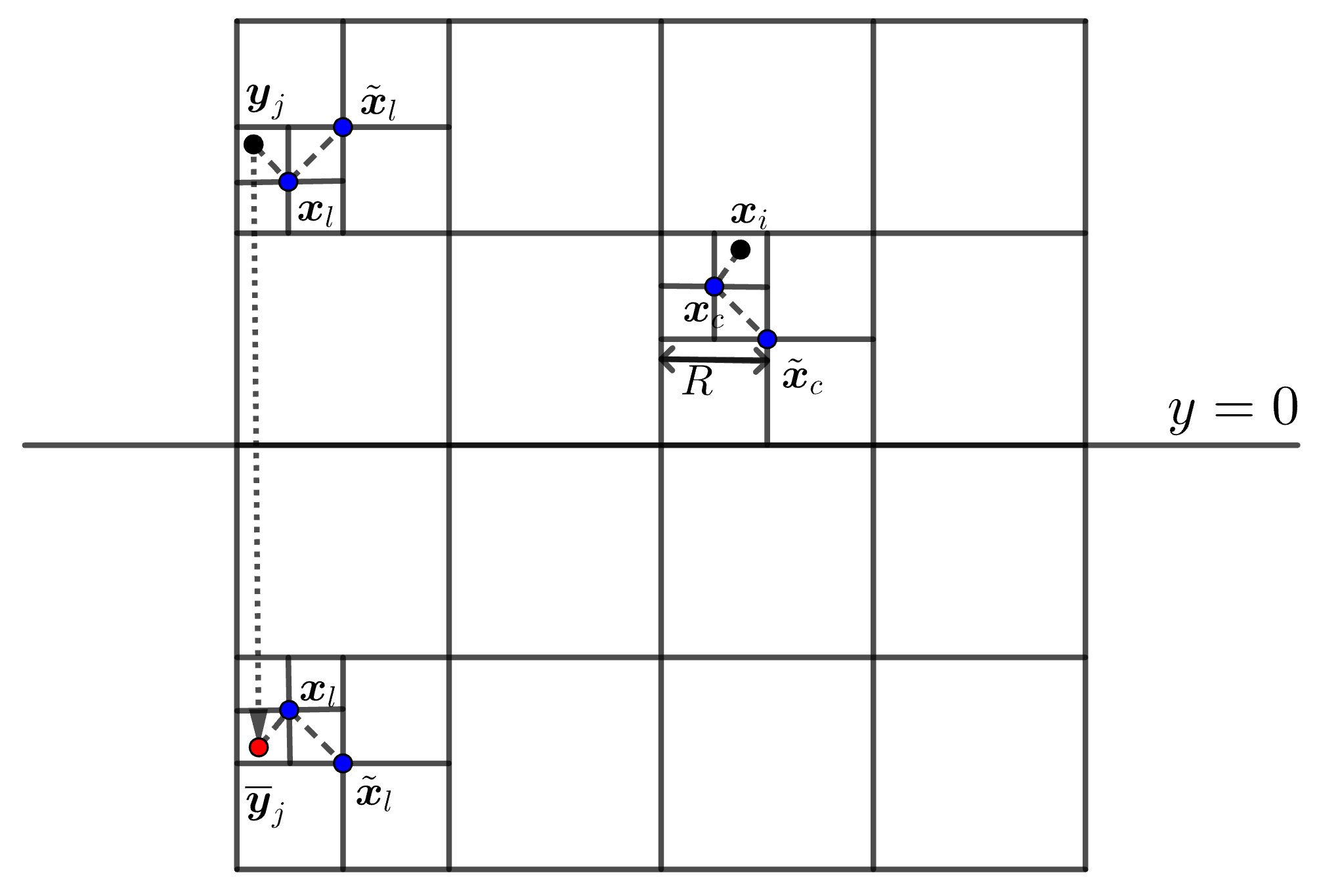}
		\caption{A typical example of $\bm x_i,  \bm x_c,  {\bm y}_j,  \bm x_l,  \tilde{\bm x}_c,  \tilde{\bm x}_l$ in the tree structure for the reaction component.}
		\label{117}
		\vspace{-20pt}
	\end{figure}
	
	\subsection{The WBFMM for the reaction field component}
	In~\cite{zhang2020exponential}, we proposed a FMM for the reaction field component of the Green's function of Helmholtz equation in multilayered media. Here, we show that a WBFMM can be developed for half space problem by using the same hybrid framework as in the free space case. Moreover, we present an error estimate for the FMM based on the line image formulation.
	\subsubsection{Expansion theory and WBFMM}
	Consider the computation of the  reaction field due to sources in a given square $B({\bm x_c})$ in the FMM tree structure, i.e., 
	\begin{equation}\label{reactionpotential}
		\Phi_{\bm{x}_{c}}^{r}(\bm y_j)=\sum_{\bm{x}_{i}\in B(\bm{x}_{c})}q_{i}{G}^{\eta}( \bm x_i,\bm y_j),
	\end{equation}
	where $\bm x_c$ is the center of $B(\bm x_c)$, $G^{\eta}(\bm x, \bm y)$ is defined in \eqref{reactioncomponent}, see Fig. \ref{117}. For the Fourier kernel $e^{\ri\lambda x+\ri\sqrt{\kappa^{2}-\lambda^{2}}y}$ in the integral representation of $G^{\eta}(\bm x, \bm y)$, the generating formulation 
	\begin{equation*}
		e^{(t-t^{-1})\frac{a}{2}}=\sum_{m=-\infty}^{\infty}J_{m}(a)t^{m},
	\end{equation*}
	of Bessel function gives
	\begin{equation}\label{eq-ME-deriv1}
		\begin{split}
			e^{\ri\lambda x_1+\ri\sqrt{\kappa^{2}-\lambda^{2}}x_2} =\sum_{|n|=0}^{\infty}\mathcal J^{+}_{n}(\kappa,\bm{x})\omega(\lambda, \kappa)^{n},
		\end{split}
	\end{equation}
	where
	$$
	\omega(\lambda, \kappa)=\frac{\sqrt{\kappa^{2}-\lambda^{2}}+\ri\lambda}{\kappa}
	$$

	By using the expansion \eqref{eq-ME-deriv1} to the reaction component, we have
	\begin{equation*}\label{GFMEexpan}
		\begin{split}
			G^{\eta}(\bm x_i, \bm y_j)
			=&\frac{1}{4\pi}\int_{-\infty}^{\infty} e^{\ri \lambda (x_1^i-x_1^c)+\ri\sqrt{\kappa^2-\lambda^2}(x_2^i-x_2^c)}\frac{e^{\ri \lambda (x_1^c-y_1^j)+ \ri\sqrt{\kappa^2-\lambda^2}(x_2^c+y_2^j)}}{\sqrt{\lambda^2-\kappa^2}}\sigma_{\eta}(\lambda){\rm d}\lambda\\
			=&\sum_{|m|=0}^{\infty}\frac{\mathcal J^{+}_{m}(\kappa,{\bm x}_i-\bm x_c)}{4\pi}\int_{-\infty}^{\infty}\omega(\lambda, \kappa)^{m}\frac{e^{\ri \lambda (x_1^c-y_1^j)+ \ri\sqrt{\kappa^2-\lambda^2}(x_2^c+y_2^j)}}{\sqrt{\lambda^2-\kappa^2}}\sigma_{\eta}(\lambda){\rm d}\lambda.
		\end{split}
	\end{equation*}
	Then, substituting the above expansion into \eqref{reactionpotential} gives
	\begin{equation}\label{reactionpotentialME}
		\Phi_{\bm x_c}^r(\bm y_j)=\sum_{|m|=0}^{\infty}M_m(\bm x_c)(-1)^mI_{-m}(\bm x_c, \bar{\bm y}_j),
	\end{equation}
	where the $\overline{\bm y}_j=(y_1^j,-y_2^j)$ is the image  coordinates of $\bm y_j$, $M_m(\bm x_c)$ is defined in \eqref{mecoefficients} and
	\begin{equation}\label{SommerfeldIntegral}
		I_{s}(\bm x,\bm y)=\frac{1}{4\pi}\int_{-\infty}^{\infty}\omega(\lambda, \kappa)^{s}\frac{e^{\ri \lambda (x_1-y_1)+ \ri\sqrt{\kappa^2-\lambda^2}(x_2-y_2)}}{\sqrt{\lambda^2-\kappa^2}}\sigma_{\eta}(\lambda){\rm d}\lambda.
	\end{equation}
	
	Similarly, given a local center $\bm x_l=(x_1^l,x_2^l)$ close to the $\overline{\bm y}_j=(y_1^j,-y_2^j)$, we have
	\begin{equation*}
		\begin{aligned}
			{G}^{\eta}(\bm x_i, \bm y_j)
			=&\frac{1}{4\pi}\int_{-\infty}^{\infty} e^{\ri \lambda (x_1^l-y_1^j)+\ri\sqrt{\kappa^2-\lambda^2}(x_2^l+y_2^j)}\frac{e^{\ri \lambda (x_1^i-x_1^l)+ \ri\sqrt{\kappa^2-\lambda^2}(x_2^i-x_2^l)}}{\sqrt{\lambda^2-\kappa^2}}\sigma_{\eta}(\lambda){\rm d}\lambda\\
			=&\sum_{|m|=0}^{\infty}\mathcal J^{+}_{m}(\kappa,\overline{\bm{y}}_j-{\bm x}_l)(-1)^mI_m(\bm x_i, \bm x_l).
		\end{aligned}
	\end{equation*}
	It follows that
	\begin{equation}\label{reactionpotentialLE}
		\Phi_{\bm x_c}^r(\bm y_j)=\sum_{|m|=0}^{\infty}L_m^{\eta}(\bm x_l)\mathcal J^{+}_{m}(\kappa,\overline{\bm{y}}_j-{\bm x}_l),
	\end{equation}
	where
	\begin{equation*}
		L_m^{\eta}(\bm x_l)=(-1)^m\sum_{\bm x_i\in{B}(\bm x_c)} q_iI_m(\bm x_i, \bm x_l).
	\end{equation*}

	As reported in~\cite{zhang2020exponential}, the M2M and L2L shifting operator is identical to those in the free space, i.e., \eqref{m2m} and \eqref{l2l}. Using the generating formulation \eqref{eq-ME-deriv1} again, we have 
	\begin{equation*}
		\begin{split}
			I_{-m}(\bm x_c, \bar{\bm y}_j)=&\frac{1}{4\pi}\int_{-\infty}^{\infty}\omega(\lambda, \kappa)^{-m}\frac{e^{\ri \lambda (x_1^c-x_1^l+x_1^l-y_1^j)+ \ri\sqrt{\kappa^2-\lambda^2}(x_2^c-x_2^l+x_2^l+y_2^j)}}{\sqrt{\lambda^2-\kappa^2}}\sigma_{\eta}(\lambda){\rm d}\lambda\\
			=&\sum_{|k|=0}^{\infty}\mathcal J^{+}_{k}(\kappa,\overline{\bm{y}}_j-{\bm x}_l)\frac{(-1)^{k}}{4\pi}\int_{-\infty}^{\infty}\frac{e^{\ri \lambda (x_1^c-x_1^l)+ \ri\sqrt{\kappa^2-\lambda^2}(x_2^c-x_2^l)}}{\omega(\lambda, \kappa)^{m-k}\sqrt{\lambda^2-\kappa^2}}\sigma_{\eta}(\lambda){\rm d}\lambda.
		\end{split}
	\end{equation*}
	Substituting back into \eqref{reactionpotentialME} leads to
	\begin{equation}\label{M2Lderive}
		\Phi_{\bm x_c}^r(\bm y_j)=\sum_{|k|=0}^{\infty}\mathcal J^{+}_{k}(\kappa,\overline{\bm{y}}_j-{\bm x}_l)\sum_{|m|=0}^{\infty}(-1)^{m+k}I_{k-m}(\bm x_c,\bm x_l)M_m(\bm x_c).
	\end{equation}
	Matching the terms in \eqref{reactionpotentialLE} and \eqref{M2Lderive} gives the M2L translation
	\begin{equation}\label{M2Lreacttranslation}
		{L}_m^{\eta}(\bm x_l)=\sum_{|k|=0}^{\infty}(-1)^{m-k}I_{m-k}(\bm x_c,\bm x_l)M_k(\bm x_c).
	\end{equation}

	Note that the M2L translation \eqref{M2Lreacttranslation} for the reaction component is also a convolution of two sequences. Consequently, FFT can be adopted to reduce the translation cost to $O(p\log p)$ in the high frequency regime and a WBFMM can be developed for the reaction component \eqref{reactionpotential} under the same hybrid framework as in the free space case while new far-field approximation truncated from \eqref{reactionpotentialME}, \eqref{reactionpotentialLE} shall be used in the high frequency regime. In the low frequency regime, we use the same scaling factor $H_m(\kappa L)$ into the new expansions \eqref{reactionpotentialME}, \eqref{reactionpotentialLE} to develop corresponding scaled approximations:
	\begin{equation*}
		\begin{aligned}
			&\Phi_{\bm x_c}^r(\bm y_j)\approx\sum_{|m|=0}^{p}\overline{M}_m(\bm x_c)\frac{(-1)^mI_{-m}(\bm x_c, \bar{\bm y}_j)}{H_m(\kappa L)},\\
			&\Phi_{\bm x_c}^r(\bm y_j)\approx\sum_{|m|=0}^{p}\overline L_m^{\eta}(\bm x_l)H_m(\kappa L)\mathcal J^{+}_{m}(\kappa,\overline{\bm{y}}_j-{\bm x}_l),
		\end{aligned}
	\end{equation*}
	with scaled coefficients similar as in the free space case.
	The shifting and translation operators for the scaled approximations can be obtained directly.

	\subsubsection{Efficient computation of the Sommerfeld-type  integrals}
\begin{figure}[htbp!]
	\centering 
	\scalebox{0.8}{
	\begin{subfigure}{0.43\textwidth}
		\centering
		\includegraphics[width=\linewidth,height=0.2\textheight]{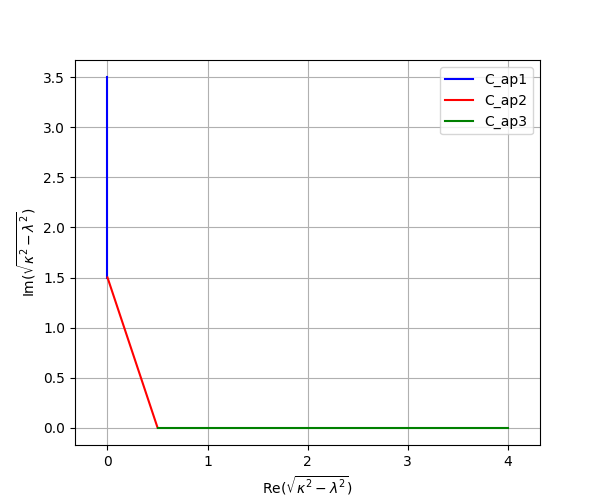}
		\caption{$\sqrt{\kappa^2-\lambda^2}$-plane}
	\end{subfigure}
	\hfill
	\begin{subfigure}{0.445\textwidth}
		\centering
		\includegraphics[width=\linewidth,height=0.2\textheight]{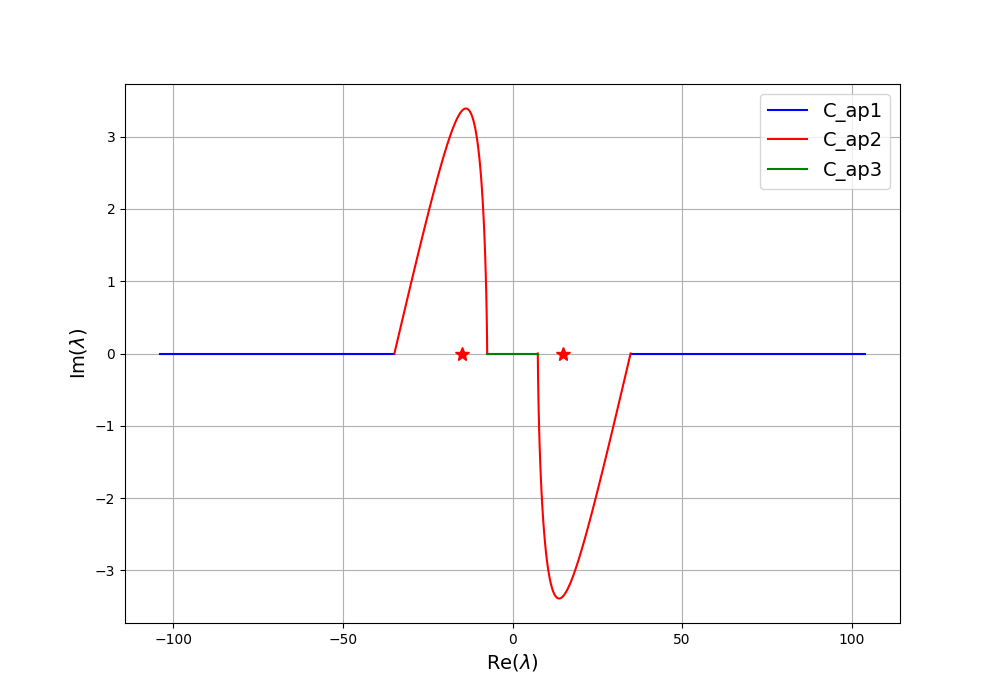}
		\caption{$\lambda$-plane}
	\end{subfigure}
	}
	\vspace{-7.5pt}
	\caption{The contours used in the three stage DCIM} 
	\label{contourplot} 
	\vspace{-15pt}
	\end{figure}

	Obviously, the efficiency and stability of the proposed WBFMM for the reaction components depend on the numerical technique for the computation of the Sommerfeld-type integrals \eqref{SommerfeldIntegral}. The DCIM has been intensively investigated (cf.~\cite{aksun1996robust,liu2004calculation,liu2002application,teo2003error,ling2000discrete}) for the computation of the zero-th order Sommerfeld-type integrals, i.e., $s=0$. Here, we employ the three stage DCIM~\cite{alparslan2010closed} to calculate the integrals \eqref{SommerfeldIntegral} for any nonnegative integer $s$. In the three stage DCIM, the following contours 
	\begin{equation*}
		\begin{split}
			&C_{\rm ap1}: k_{z1}(t)=\ri \kappa\Big[\frac{T_2}{T_3+1}+t\Big],\quad 0\leq t\leq T_{1},\\
			&C_{\rm ap2}: k_{z2}(t)=\frac{\kappa}{T_3+1}\Big[1-\frac{t}{T_2}+\ri t\Big],\quad 0\leq t\leq T_{2},\\
			&C_{\rm ap3}: k_{z3}(t)=\kappa\Big[1-\frac{t}{T_3+1}\Big],\quad 0\leq t\leq T_{3},
		\end{split}
	\end{equation*}
	in the $k_z=\sqrt{\kappa^2-\lambda^2}$-plane are used; see Fig.\ref{contourplot} (a). Consequently, the contours in the $\lambda$ plane can be calculated directly.
	As shown in Fig. \ref{contourplot} (b), the contour $C_{\rm ap}=C_{\rm ap1}^{\pm}\cup C_{\rm ap2}^{\pm}\cup C_{\rm ap3}^{\pm}$ is defined such that it detours around the singular points at 
	$\lambda=\pm \kappa$. By applying Cauchy’s theorem, the original SIP can be deformed into $C_{\rm ap}$ which gives
	\begin{equation}\label{SommerfeldIntegralnewcontour}
		I_{s}(\bm x,\bm y)=\frac{1}{4\pi}\int_{C_{\rm ap}}\omega(\lambda, \kappa)^{s}\frac{e^{\ri \lambda (x_1-y_1)+ \ri\sqrt{\kappa^2-\lambda^2}(x_2-y_2)}}{\sqrt{\lambda^2-\kappa^2}}\sigma_{\eta}(\lambda){\rm d}\lambda.
	\end{equation}

	The three stage complex image approximation 
	\begin{equation}\label{cplximagapp}
		\sigma_{\eta}(\lambda)\approx \sum\limits_{l=1}^3\sum\limits_{i=1}^{N_{l}}a_{i}^{(l)}e^{-\alpha_{i}^{(l)}\sqrt{\kappa^2-\lambda^2}},\quad \lambda\in C_{ap1}^+\cup C_{ap2}^+\cup C_{ap3}^+.
	\end{equation}
	for the density $\sigma_{\eta}(\lambda)$ is obtained by using the generalized pencil of function (GPOF) method (cf.~\cite{grant2011comparison,sarkar1995using,hua1989generalized}).
	Substituting \eqref{cplximagapp} into \eqref{SommerfeldIntegralnewcontour} and applying Cauchy theorem again gives
	\begin{equation*}
		\begin{split}
			I_{s}(\bm x,\bm y)&\approx\frac{1}{4\pi}\int_{C_{\rm ap}}\omega(\lambda, \kappa)^{s}\frac{e^{\ri \lambda (x_1-y_1)-\sqrt{\lambda^2-\kappa^2}(x_2-y_2)}}{\sqrt{\lambda^2-\kappa^2}}\sum\limits_{l=1}^3\sum\limits_{i=1}^{N_{l}}a_{i}^{(l)}e^{-\alpha_{i}^{(l)}\sqrt{\kappa^2-\lambda^2}}{\rm d}\lambda\\
			&=\frac{1}{4\pi}\sum\limits_{l=1}^3\sum\limits_{i=1}^{N_{l}}a_{i}^{(l)}\int_{SIP}\frac{e^{-\sqrt{\lambda^2-\kappa^2}(x_2-y_2+\ri\alpha_{i}^{(l)})}}{ \sqrt{\lambda^2-\kappa^2}}e^{\ri\lambda(x_1-y_1) }\omega(\lambda, \kappa)^{s}d\lambda.
		\end{split}
	\end{equation*}
	
	The DCIM for the computation of the  Sommerfeld-type integrals, i.e., $I_s(\bm x, \bm y)$ use the Sommerfeld identity
	\begin{equation}\label{sommerfeldidentity}
		H_n(\kappa\rho_{\bm  x})e^{\ri n\theta_{\bm x}}=\frac{1}{\ri\pi}\int_{-\infty}^{\infty}\frac{e^{\ri\lambda x_1-\sqrt{\lambda^2-\kappa^2}x_2}}{\sqrt{\lambda^2-\kappa^2}}\omega(\lambda,\kappa)^{-n}d\lambda,\quad \forall n\in\mathbb Z,\quad x_2>0,
	\end{equation}
	which holds for complex-valued $x_2=a+\ri b$ with complex distance defined as \\$\rho_{\bm x}=\sqrt{x_1^2+(a+\ri b)^2}$. As a result, we have
	\begin{equation}\label{DCIMapp}
		\begin{split}
			I_{s}(\bm x,\bm y)\approx(-1)^s\frac{\ri}{4}\sum\limits_{l=1}^3\sum\limits_{i=1}^{N_{l}}a_{i}^{(l)}H_s(\kappa\rho_{\bm x-\bm y+\bm z_{i}^{(l)}})e^{-\ri s\theta_{\bm x-\bm y+\bm z_{i}^{(l)}}},\\
		\end{split}
	\end{equation}
	where $\bm z_{i}^{(l)}=(0,\ri\alpha_{i}^{(l)})$ is a complex coordinates and 
	$$\rho_{\bm x-\bm y+\bm z_{i}^{(l)}}=\sqrt{(x_1-y_1)^2+(x_2-y_2+\ri\alpha_{i}^{(l)})^2}.$$ 
	
	In the implementation of the proposed WBFMM, we pre-calculate the three stage complex image approximation \eqref{cplximagapp} for the density $\sigma_{\eta}(\lambda)$ and then use approximation \eqref{DCIMapp} to calculate all $I_{s}(\bm x,\bm y)$ efficiently. 

	\subsubsection{Truncation error estimates}
	In the FMM, the infinite series of multipole expansions \eqref{reactionpotentialME} and local expansions \eqref{reactionpotentialLE} are truncated. Here, we present an error estimate for the truncated expansions and their shifting and translation operators based on the line image representation of the reaction component~\cite{o2014efficient,cho2018heterogeneous}.  For the simplicity of the analysis, only the mass-like ($\eta>0$) impedance is considered. Actually, the case of spring-like impedance has the same order of convergence but with larger constant depends on $\eta$. 
	
	By the identity
	\begin{equation*}
		\dfrac{1}{\sqrt{\lambda^2-\kappa^2}-\ri\eta}=\int_{0}^{\infty}e^{\ri\eta\alpha-\sqrt{\lambda^2-\kappa^2}\alpha}{\rm d}\alpha,
	\end{equation*}
	and the Sommerfeld identity \eqref{sommerfeldidentity}, $G^{\eta}(\bm x, \bm y)$ has the image representation  
	\begin{equation*}
		\begin{aligned}
			{G}^{\eta}( \bm x,\bm y)=&\frac{1}{4\pi}\int_{-\infty}^{\infty} \frac{e^{\ri \lambda (x_1-y_1)-\sqrt{\lambda^2-\kappa^2}(x_2+y_2)}}{\sqrt{\lambda^2-\kappa^2}}\Big(1+\dfrac{2\ri\eta}{\sqrt{\lambda^2-\kappa^2}-\ri\eta}\Big){\rm d}\lambda\\
			=&G_\kappa(\bm{x},\overline{\bm y})+\frac{\ri\eta}{2\pi}\int_{-\infty}^{\infty} \frac{e^{\ri \lambda (x_1-y_1)-\sqrt{\lambda^2-\kappa^2}(x_2+y_2)}}{\sqrt{\lambda^2-\kappa^2}}\int_{0}^{\infty}e^{\ri\eta\alpha-\sqrt{\lambda^2-\kappa^2}\alpha}{\rm d}\alpha{\rm d}\lambda\\
			=&G_\kappa(\bm{x},\overline{\bm y})+2\ri\eta\int_{0}^{\infty}G_\kappa(\bm{x},\overline{\bm y}-\alpha{\bm e}_y) e^{\ri\eta\alpha}{\rm d}\alpha.\\
		\end{aligned}
	\end{equation*}
	Here, $\overline{\bm y}=(y_1,-y_2)$ is the image coordinates of $\bm y$ and ${\bm e}_y=(0,1)$ is the unit normal vector in the  $y$ direction. Similarly,	we further have
	\begin{equation}\label{lineimagehighorder}
		\begin{aligned}
			I_{s}(\bm x,\bm y)
			=&\frac{\ri}{4}\mathcal H_{-s}^+(\kappa, \bm x-\bm y)-\frac{\eta}{2}\int_{0}^{\infty} \mathcal H_{-s}^+(\kappa,\bm  x-\bm y+\alpha\bm e_y) e^{\ri\eta\alpha}{\rm d}\alpha.
		\end{aligned}
	\end{equation}
	
	As in \eqref{errml}, we denote the truncated remainder of the expansions \eqref{reactionpotentialME}, \eqref{reactionpotentialLE} and \eqref{M2Lderive} by :
	\begin{equation}\label{expansionsandtranslations}
		\begin{aligned}
			&\widetilde{\mathcal{R}}_{p}^{M}(\overline{\bm y}_j)=\sum_{|m|=p+1}^{\infty}M_{m}(\bm{x}_{c})(-1)^mI_{-m}(\bm{x}_{c}, \overline{\bm y}_j), \\
			&\widetilde{\mathcal{R}}_{p}^{L}(\overline{\bm y}_j)=\sum_{|m|=p+1}^{\infty}L_m^{\eta}(\bm x_l)\mathcal J^{+}_{m}(\kappa,\overline{\bm{y}}_j-{\bm x}_l), \\
			&\widetilde{\mathcal{R}}_{p}^{ML}(\overline{\bm y}_j)=\sum_{|m|=0}^{p}\sum_{|k|=p+1}^{\infty}M_{m}(\bm{x}_{c})\mathcal J^{+}_{k}(\kappa,{\overline{\bm y}_j-\bm{x}_{l}})(-1)^{m-k}I_{k-m}(\bm x_c, \bm x_l).
		\end{aligned}
	\end{equation}
	Using the formula \eqref{lineimagehighorder}, the definitions in \eqref{errml}  gives
	\begin{equation}\label{meandle}
		\begin{split}
			\widetilde{\mathcal{R}}_{p}^{M}(\overline{\bm y}_j)
			&= \frac{\ri}{4}\mathcal{R}_{p}^{M}(\overline{\bm y}_j)-\frac{\eta}{2}\int_0^{\infty}\mathcal{R}_{p}^{M}(\overline{\bm y}_j-\alpha\bm{e}_y)e^{\ri\eta\alpha}{\rm d}\alpha,\\
			\widetilde{\mathcal{R}}_{p}^{L}(\overline{\bm y}_j)
			&=\frac{\ri}{4}\mathcal{R}_{p}^{L}(\overline{\bm y}_j)-\frac{\eta}{2}\int_0^{\infty}\mathcal{R}_{p}^{L}(\overline{\bm y}_j-\alpha\bm{e}_y)e^{\ri\eta\alpha}{\rm d}\alpha,\\
			\widetilde{\mathcal{R}}_{p}^{ML}(\overline{\bm y}_j)
			&=\frac{\ri}{4}\mathcal{R}_{p}^{ML}(\overline{\bm y}_j)-\frac{\eta}{2}\int_0^{\infty}\mathcal{R}_{p}^{ML}(\overline{\bm y}_j-\alpha\bm{e}_y)e^{\ri\eta\alpha}{\rm d}\alpha.
		\end{split}
	\end{equation}
	We shall give error analysis based on the following estimates of the Bessel functions.
	\begin{lemma}[{\cite{olver2010nist}}]\label{Jnestimate}
		For every integer $n\ge0$ and every real $z\ge0$,
		\[
		|J_n(z)|\le\frac{1}{\Gamma(n+1)}(\frac{z}{2})^n,\qquad
		|J_n(z)|\le
		\begin{cases}
			1,&n=0,\\
			\frac{\sqrt{2}}{2},&n\ge1.
		\end{cases}
		\]
	\end{lemma}
	
	\begin{lemma}\label{Hnmonotonicity} 
		For $z>0$, $|H_n(z)|$ strictly decreases in $z$ for
		fixed integer $n$, and strictly increases in $|n|$ for fixed $z$. Moreover, for any integer $n\ge2$, we have
		\[
		|H_n(z)|\le
		\begin{cases}\label{eq:H-polynomial-bound}
			\displaystyle \frac{\sqrt2\,C_n(z)}{\pi}
			\left(\frac2z\right)^n(n-1)!, & 0<z\le n-1,\\
			\displaystyle 7n^{-\frac{1}{3}},& z\ge n-1,
		\end{cases}
		\]
		where 
		$$C_n(z) = -Y_n(z) \left( \frac{z}{2} \right)^n \frac{\pi}{(n-1)!}.$$
		For fixed $n$, we can check that $C_n(z)$ is strictly increasing in $(0,  n-1]$. On the other hand,  for any fixed $z\in (0, n-1]$, we have $C_n(z)>C_{n+1}(z)>1$ and $C_n(z)\to1$ as $n\to\infty$.
	\end{lemma}

	\begin{lemma}[{\cite{olver2010nist}}]\label{Hnestimate2}
		For every integer $n$ and real number $z>0$, we have
		\begin{gather*}
			H_n(z)=\sqrt{\frac2{\pi z}}e^{\ri(z-\frac{n\pi}{2}-\frac{\pi}{4})}[1+R_1(n,z)],\quad
			|R_1(n,z)|\le \frac{|4n^2-1|}{4z}e^{\frac{|4n^2-1|}{4z}}.
		\end{gather*}
	\end{lemma}
	
	
	Using Lemmas \ref{Hnmonotonicity} and \ref{Hnestimate2}, we obtain the following estimate for the tail part of the line image integral. A detailed proof is deferred to Appendix B.
	\begin{lemma}\label{lem:common-line-tail}
		Let $\kappa>0$, $\eta>0$, and $\bm x=(x_1,x_2)\in\mathbb R^2$  such that $x_2\ge0$, and $|\bm x|>0$.
		For  $p\ge\kappa |\bm x|+1$,  $p\in\mathbb  N$ and  real number $\alpha$ define
		\[
		A(p)=\sqrt{\left(\frac{p-1}{\kappa}\right)^2-x_1^2}-x_2,\quad \bm  x(\alpha)=\bm x+\alpha\bm e_y.
		\]
		Then,  we have estimate 
		\begin{equation}\label{tail_intergal}
			\Big|\int_{A(p)}^{\infty}\mathcal H_{m}^{\pm}(\kappa,\bm x(\alpha))e^{\ri\eta\alpha}\,\mathrm{d}\alpha\Big|\le C_{\rm tail}\; p^{\frac{5}{3}}, \quad|m|\leq p,
		\end{equation} 
		where $C_{\rm tail}>0$ is a constant independent of $m,p$ and $\bm x$.
	\end{lemma}
	

	\begin{theorem}\label{ReactionMeLetruncationerror}
		Let $B(\bm  x_c)$, $B(\bm  x_l)$ be two non-neighboring squares in  the FMM dual trees for the reaction component $\Phi^r(\bm y_j)$ with centers given by $\bm x_c$ and $\bm x_l$, $\{(\bm x_i,  q_i)\}$ be the source group in $B(\bm  x_c)$ and $\bar{\bm y}_j$ be a point in $B(\bm  x_l)$. Suppose $\kappa>0$, $\eta>0$ and denote by
		\begin{equation*}
			\gamma_M=\sup\frac{|\bm x_i-\bm x_c|}
			{|\overline{\bm y}_j-\bm x_c|},\quad \gamma_L=\sup\frac{|\overline{\bm y}_j-\bm x_l|}
			{|\bm x_i-\bm x_l|},\quad 
			a=\sup|\overline{\bm y}_j-\bm x_c|,\quad
			c=\sup|\bm x_i-\bm x_l|.
		\end{equation*}
		Then, for every integer $p\ge\max\{\kappa a+1,\kappa c+1\}$,
		\begin{equation}\label{eq:reaction-ME-corrected}
			\begin{aligned}
				|\widetilde{\mathcal R}_p^M(\overline{\bm y}_j)|
				&\le Q\left[\left(\frac{1}{2(p+1)}+\frac{\eta}{\kappa}\right)\frac{\sqrt2\,C_{p+1}(\kappa a)}{\pi(1-\gamma_M)}
				+ C_{\rm tail}\eta C_M\right]\gamma_M^{p+1},\\
				|\widetilde{\mathcal R}_p^L(\overline{\bm y}_j)|
				&\le
				Q\left[\left(\frac{1}{2(p+1)}+\frac{\eta}{\kappa}\right)\frac{\sqrt2\,C_{p+1}(\kappa c)}{\pi(1-\gamma_L)}
				+ C_{\rm tail}\eta C_L\right]\gamma_L^{p+1},
			\end{aligned}
		\end{equation}
		where $C_M$ and $C_L$ are bounded.
	\end{theorem}
	\begin{proof}
		Set $\bm r=\bm x_i-\bm x_c$, $
		\bm R_\alpha=\overline{\bm y}_j-\bm x_c-\alpha\bm{e}_y$. 
		From \eqref{meandle}, we have
		\begin{equation}\label{estimateMe}
			|\widetilde{\mathcal R}_p^M(\overline{\bm y}_j)|  \le\frac{1}{4}|\mathcal{R}_{p}^{M}(\overline{\bm y}_j)|+\frac{\eta}{2}\left|\sum_{|m|>p}M_m(\bm{x}_c)\int_{0}^{\infty}\mathcal H_m^+(\kappa,\bm{R}_\alpha)e^{\ri\eta\alpha}\,\mathrm d\alpha\right|.
		\end{equation}
		Apparently, the estimates of ~\eqref{freeMeLeestimates} gives
		\begin{equation}\label{MeFirstTerm}
			\frac{1}{4}|\mathcal R_p^M(\overline{\bm y}_j)|\le\frac{\sqrt2QC_{p+1}(\kappa a)}{2\pi (1-\gamma_M)}\frac{\gamma_M^{p+1}}{p+1}.
		\end{equation}
		For the integral term, we split the integral as follows
		\begin{equation}
			\int_{0}^{\infty}\mathcal H_m^+(\kappa,\bm{R}_\alpha)e^{\ri\eta\alpha}\,\mathrm d\alpha=\Big(\int_{0}^{A(|m|)}+\int_{A(|m|)}^{\infty}\Big)\mathcal H_m^+(\kappa,\bm{R}_\alpha)e^{\ri\eta\alpha}\,\mathrm d\alpha,
		\end{equation}
		where 
		$$
		A(|m|)=\sqrt{\left(\frac{|m|-1}{\kappa}\right)^2-(\bar y_j^1-x_c^1)^2}-(x_c^2-\bar y_j^2),
		$$
		is the threshold such that $\kappa|\bm{R}_{\alpha}|=|m|-1$ if $\alpha=A(|m|)$. Therefore, $|\mathcal H_m^+(\kappa, \bm{R}_{\alpha})|$ for $\alpha\in[0,A(|m|)]$ can be  estimated  by   Lemma  \ref{Hnmonotonicity} and the tail part on $[A(|m|), +\infty)$ can be estimated by Lemma \ref{lem:common-line-tail}. 
		
		Firstly, using Lemma~\ref{Jnestimate} and \ref{Hnmonotonicity}, we obtain
		\begin{equation}\label{MePrincipleTerm}
			\begin{split}
				&\frac{Q\eta}{2}\left|\sum_{|m|>p}\mathcal J_m^-(\kappa,\bm r)\int_{0}^{A(|m|)}\mathcal H_m^+(\kappa,\bm{R}_\alpha)e^{\ri\eta\alpha}\,\mathrm d\alpha\right|\\
				\le&\sum_{m>p}\frac{\sqrt2Q\eta\,C_{m}(\kappa|\bm{R}_0|)}\pi\frac{A(m)}{m}
				\Big|\frac{\bm r}{\bm{R}_0}\Big|^m
				\le\frac{\sqrt2Q\eta\,C_{p+1}(\kappa a)}{\pi\kappa(1-\gamma_M)}\gamma_M^{p+1}.
			\end{split}
		\end{equation}
		Secondly, by the assumption $p\ge \kappa a+1$ and using Lemmas~\ref{Jnestimate} and \ref{lem:common-line-tail} give
		\begin{align*}
			\Big|\sum_{m>p}\mathcal J_m^-(\kappa,\bm r)\int_{A(m)}^\infty\mathcal H_m^+(\kappa,\bm{R}_\alpha)e^{\ri\eta\alpha}\,\mathrm d\alpha\Big|\le C_{\rm tail}\gamma_M^{p+1}\sum_{m>p}\frac{m^\frac{5}{3}}{m!}\Big(\frac{\kappa |\bm{R}_0|}{2}\Big)^m.
		\end{align*}
		Denote by
		\[
		u_m=\frac{m^{\frac{5}{3}}}{m!}\left(\frac{\kappa |\bm{R_0}|}{2}\right)^m.
		\]
		Then, the assumption $p\ge \kappa a+1$ implies
		\begin{align*}
			\frac{u_{m+1}}{u_m}=\left(1+\frac1m\right)^{\frac{5}{3}}\frac{\kappa|\bm{R}_0|}{2(m+1)}\le\left(\frac{m+1}{m}\right)^{2}\frac{m-1}{2(m+1)}=\frac{m^2-1}{2m^2}<\frac12.
		\end{align*}
		It follows that
		\begin{equation}\label {MEtail}
			\sum_{m>p} u_m\le 2u_{p+1}=2\frac{(p+1)^\frac{5}{3}}{(p+1)!}\Big(\frac{\kappa |\bm{R}_0|}{2}\Big)^{(p+1)}\le\sqrt{\frac2\pi}(p+1)^{\frac{7}{6}}\left(\frac{e\kappa|\bm{R}_0|}{2(p+1)}\right)^{p+1}.
		\end{equation}
		where the Stirling's inequality
		\[
		n!\ge\sqrt{2\pi n}\left(\frac ne\right)^n, \quad \forall n\ge1,
		\]
		is used to derive the last inequality.
		For fixed $\kappa|\bm{R}_0|$, the sequence
		$(p+1)^{\frac{7}{6}}\left(\frac{e\kappa|\bm{R}_0|}{2(p+1)}\right)^{p+1}$
		is bounded and tends to zero as $p\to\infty$. The same estimate for the summation $\sum\limits_{m<-p}$ can  be  obtained similarly. Therefore, we obtain
		\begin{equation}\label{MeInfinityTerm}
			\frac{Q|\eta|}{2}\left|\sum_{|m|>p}\mathcal J_m^-(\kappa,\bm r)\int_{A(|m|)}^\infty\mathcal H_m^+(\kappa,\bm{R}_\alpha)e^{\ri\eta\alpha}\,\mathrm d\alpha\right|\le Q|\eta|C_{\rm tail}C_M\gamma_M^{p+1}.
		\end{equation}
		where
		$$
		C_M=\sqrt{\frac2\pi}\max_{p\ge\lceil\kappa a+1\rceil}(p+1)^{\frac{7}{6}}\left(\frac{e\kappa a}{2(p+1)}\right)^{p+1}.
		$$
		The error  estimate \eqref{eq:reaction-ME-corrected} follows by using \eqref{MeFirstTerm}, \eqref{MeInfinityTerm} and \eqref{MePrincipleTerm} in \eqref{estimateMe} and the estimate of $\widetilde{\mathcal R}_p^L$ can be  obtained by mimicking the proof above.
	\end{proof}

	\begin{theorem}\label{thm:reaction-translations-corrected}
		Let $B(\bm  x_c)$ and $B(\bm  x_l)$ be two  non-neighboring squares in  the FMM  tree with centers given by $\bm x_c$ and $\bm x_l$, $\{(\bm x_i,  q_i)\}$ be the source group in $B(\bm  x_c)$ and $\overline{\bm y}_j$ be a point in $B(\bm  x_l)$.  Suppose $\kappa>0$, $\eta>0$ and denote by
		\begin{equation}\label{M2ML2LM2LGeometricSuperma2}
			\gamma_{ML}=\sup\frac{|\overline{\bm y}_j-\bm x_l|}{|\bm x_l-\bm x_c|},\quad
			b=\sup\frac{|\bm x_i-\bm x_c|}{|\bm x_l-\bm x_c|}.
		\end{equation}
		Then, for every integer $p\ge\kappa  |\bm x_c-\bm x_l|+1$,  the M2L translation remainders has estimate
		\begin{equation}\label{eq:ML-corrected}
			|\widetilde{\mathcal R}^{ML}_p|
			\leq\left(\frac{1}{4}+\frac{\eta p}{\kappa}\right)\frac{12\sqrt{2}QC_{p+1}(\kappa|\bm{R}_0|)}{-\pi (3\ln \gamma_{ML}+2)}\frac{(\gamma_{ML}e^{\frac{3b}{2}})^{p}}{p}+C_{ML}\gamma_{ML}^{p+1},
		\end{equation}
		where $C_{ML}$ is the constant defined in \eqref{CMLconstant}.
	\end{theorem}
	
	\begin{proof}
		Set $\bm r=\bm x_i-\bm x_c, \bm r'=\overline{\bm y}_j-\bm x_l, \bm R_\alpha=\bm x_l-\bm x_c-\alpha\bm e_y$. From \eqref{meandle}, we have
		\begin{equation*}
			\widetilde{\mathcal R}_p^{ML}
			=\frac{\ri}{4}\mathcal{R}_{p}^{ML}(\overline{\bm y}_j)-\frac{\eta}{2}\int_0^{\infty}\mathcal{R}_{p}^{ML}(\overline{\bm y}_j-\alpha\bm{e}_y)e^{\ri\eta\alpha}{\rm d}\alpha.
		\end{equation*}
		For the estimate of the integral term, we set $q=|k|+|m|$ and define
		$$
		A(q)=\sqrt{\left(\frac{q-1}{\kappa}\right)^2-(x^l_1-x^c_1)^2}-(x^c_2-x^l_2)<\frac{q}{\kappa}.
		$$
		Using Lemma~\ref{Hnmonotonicity} and Lemma~\ref{lem:common-line-tail} and the assumption $p>\kappa |\bm R_0|+1$, we bound the error as follows
		\begin{equation}\label{theboundofM2L}
			\begin{split}
				|\widetilde{\mathcal R}_p^{ML}|
				\le&\frac{1}{4}|\mathcal{R}_{p}^{ML}(\overline{\bm y}_j)|+\frac{Q\eta}{2}\sum_{|m|\leq p}\sum_{|k|>p}\left[\int_0^{A(q)}|H_{q}(\kappa|\bm{R}_{\alpha}|)|\mathrm d\alpha\right.\\
				&\left.+\left|\int_{A(q)}^\infty\mathcal H_{m-k}^-(\kappa,\bm R_\alpha)e^{\ri\eta\alpha}\,\mathrm d\alpha\right|\right]|J_m(\kappa|\bm{r}|)J_{k}(\kappa|\bm{r}'|)|\\
				<&\frac{1}{4}|\mathcal{R}_{p}^{ML}(\overline{\bm y}_j)|+2Q\eta \sum_{m=0}^{p}\sum_{k=p+1}^{\infty}|J_m(\kappa|\bm{r}|)J_{k}(\kappa|\bm{r}'|)|\Big(\frac{q}{\kappa}|H_{q}(\kappa|\bm{R}_0|)|+C_{\rm tail}q^{\frac{5}{3}}\Big)
			\end{split}
		\end{equation}
		where $Q$ is the summation of the charges in $B(\bm{x}_c)$.
		
		Using the estimates of (\ref{freeM2MM2LL2Lestimates}), we have
		\begin{equation}\label{firstpartest}
			\frac{1}{4}|\mathcal{R}_{p}^{ML}(\overline{\bm y}_j)|\leq\frac{3\sqrt{2}QC_{p+1}(\kappa|\bm{R}_0|)}{-\pi (3\ln \gamma_{ML}+2)}\frac{(\gamma_{ML}e^{\frac{3b}{2}})^{p}}{p}.
		\end{equation}
		By		Lemmas~\ref{Jnestimate} and \ref{Hnmonotonicity} and the inequality
		\begin{equation*}
			\frac{(k+m-1)!}{k!}\leq \Big(k+\frac{m}{2}\Big)^{m-1},\quad \forall k>m\geq 0.
		\end{equation*}
		we have
		\begin{equation}\label{Eq:firstpartest}
			|J_m(\kappa|\bm{r}|)J_{k}(\kappa|\bm{r}'|)H_{q}(\kappa |\bm{R}_0|)|
			\le\frac{\sqrt2\,C_{p+1}(\kappa |\bm R_0|)}{\pi}\frac{(k+\frac{m}{2})^{m-1}}{m!}b^m\gamma_{ML}^{k}
		\end{equation}
		for $k>m\geq 0$, where $b$ and $\gamma_{ML}$ are defined by \eqref{M2ML2LM2LGeometricSuperma2}.
		For same-level nonadjacent squares of size $h$, we have $|\bm R_0|\geq 2h$ and $|\bm x_i-\bm x_c|\leq \frac{h}{\sqrt2},|\overline{\bm y}_j-\bm x_l|\leq \frac{h}{\sqrt2}$. Thus, we calculate that $b,\gamma_{ML}\le\frac{\sqrt{2}}{4}$ and
		\begin{equation*}
			\begin{split}
				\frac{\mathrm d}{\mathrm dk}\ln\bigl((k+\frac{m}{2})^{m}\gamma_{ML}^k\bigr)=\frac{m}{k+\frac{m}{2}}+\ln{\gamma_{ML}}\le \frac{2}{3}+\ln{\gamma_{ML}}\le\frac{2}{3}-\frac{\ln{8}}{2}<0, 
			\end{split}
		\end{equation*}
		for all $ k>m\geq 0$. Then, the monotonic decreasing of $(k+\frac{m}{2})^{m}\gamma_{ML}^k$ with respect to $k$ gives
		\begin{equation*}
			\begin{split}
				\sum_{k=p+1}^{\infty}(k+\frac{m}{2})^{m}\gamma_{ML}^k&\le\int_p^\infty(k+\frac{m}{2})^{m}\gamma_{ML}^k\,\mathrm dk \le\int_p^\infty \frac{d(k+\frac{m}{2})^{m}\gamma_{ML}^k}{(\frac{2}{3}+\ln{\gamma_{ML}})} \\
				&\leq\frac{(p+\frac{m}{2})^{m}\gamma_{ML}^p}{-(\ln{\gamma_{ML}}+\tfrac23)}\leq\frac{(\frac{3p}{2})^m\gamma_{ML}^p}{-(\ln{\gamma_{ML}}+\tfrac23)},\quad \forall m=0,1,\cdots, p.
			\end{split}
		\end{equation*}
		Summing up  \eqref{Eq:firstpartest} w.r.t. $m$ and $k$ and using the above estimate gives us
		\begin{equation}\label{M2Lfirstterm}
			\begin{split}
				&\sum_{m=0}^{p}\sum_{k=p+1}^{\infty}\frac{2Q\eta q}{\kappa}|J_m(\kappa|\bm{r}|)J_{k}(\kappa|\bm{r}'|)H_{q}(\kappa|\bm{R}_0|)|\\
				\le&\frac{4Q\eta}{\kappa}\frac{\sqrt{2}C_{p+1}(\kappa |\bm R_0|)}{-\pi(\ln{\gamma_{ML}+\frac{2}{3}})}\gamma_{ML}^p\sum_{m=0}^{p}\frac{(\frac{3pb}{2})^m}{m!}\le\frac{12\eta}{\kappa}\frac{\sqrt{2}QC_{p+1}(\kappa |\bm R_0|)}{-\pi(3\ln{\gamma_{ML}+2)}}(e^{\frac{3b}{2}}\gamma_{ML})^p.
			\end{split}
		\end{equation}
		
		Using Lemmas~\ref{Jnestimate} and the definition of $\gamma_{ML}$, the third part can be estimated as follows
		\begin{align*}
			\sum_{m=0}^{p}\sum_{k=p+1}^{\infty}&q^{\frac{5}{3}}|J_m(\kappa|\bm{r}|)J_{k}(\kappa|\bm{r}'|)|
			\le\sum_{m=0}^{p}\sum_{k=p+1}^{\infty}\frac{1}{k!}\Big(\frac{\kappa|\bm r'|}{2}\Big)^{k}(m+k)^{\frac{5}{3}}\\
			&\le(p+1)\sum_{k=p+1}^{\infty}\frac{(2k)^\frac{5}{3}}{k!}\Big(\frac{\kappa|\bm r'|}{2}\Big)^k
			\le4(p+1)\gamma_{ML}^{p+1}
			\sum_{k=p+1}^{\infty}
			\frac{k^\frac{5}{3}}{k!}\Big(\frac{\kappa|\bm{R}_0|}{2}\Big)^k.
		\end{align*}
		Further, using the estimate \eqref {MEtail}, we obtain
		\begin{equation}\label{M2Lsecondterm}
			\sum_{m=0}^{p}\sum_{k=p+1}^{\infty}q^{\frac{5}{3}}|J_m(\kappa|\bm{r}|)J_{k}(\kappa|\bm{r}'|)|\le4\sqrt{\frac2\pi}(p+1)^{\frac{13}{6}}\left(\frac{e\kappa|\bm{R}_0|}{2(p+1)}\right)^{p+1}\gamma_{ML}^{p+1}.
		\end{equation}
		Finally, substituting the estimates \eqref{firstpartest}, \eqref{M2Lfirstterm} and \eqref{M2Lsecondterm} into \eqref{theboundofM2L}, we obtain the error estimate \eqref{eq:ML-corrected} where 
		\begin{equation}\label{CMLconstant}
			C_{ML}
			=8\sqrt{\frac2\pi}Q\eta C_{\rm tail}\,\max_{p\ge\lceil\kappa |\bm R_0|+1\rceil}(p+1)^{\frac{13}{6}}\left(\frac{e\kappa|\bm R_0|}{2(p+1)}\right)^{p+1}.
		\end{equation}
		
	\end{proof}

	\section{Numerical Examples}\label{sect4}
	
	In this section, we present some numerical examples to show the effectiveness of the WBFMM for $N$-body problems in the half-plane and the FMM accelerated boundary integral method for scattering problems in a wide frequency regime. The computations were performed on a workstation with an Intel(R) Core(TM) i9-12900K processor and 64 GB of RAM.
	
	%
	\subsection{Runtime measurements for the WBFMM}
\begin{figure}[htbp!]
		\centering
		\scalebox{0.8}{
		\begin{minipage}[t]{0.4\textwidth}
			\centering
			\includegraphics[width=\textwidth,height=0.22\textheight]{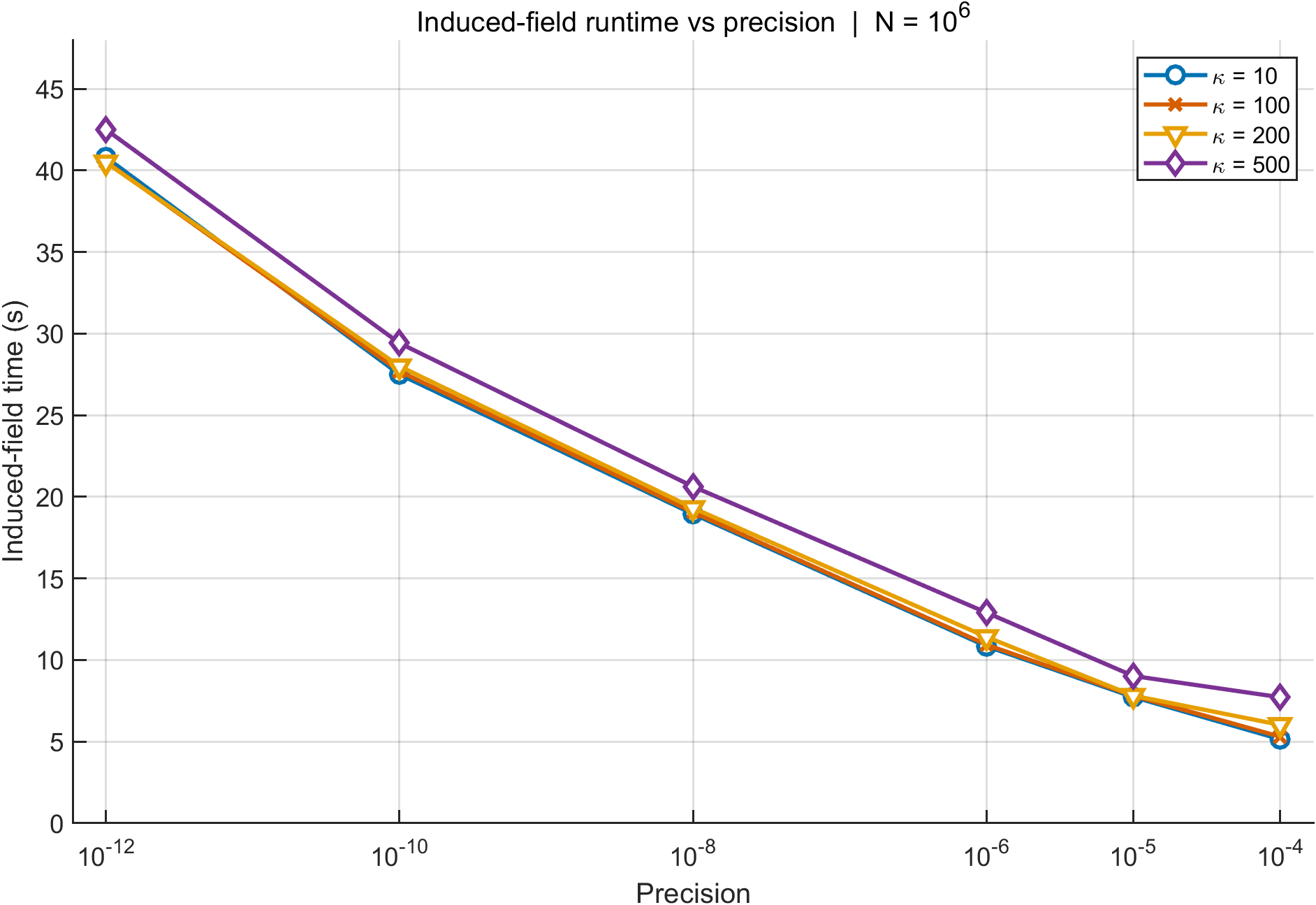}
			\caption{CPU time versus tolerance}
			\label{4-8}
		\end{minipage}
		\hspace{40pt}
		\begin{minipage}[t]{0.47\textwidth}
			\centering
			\includegraphics[width=\textwidth,height=0.22\textheight]{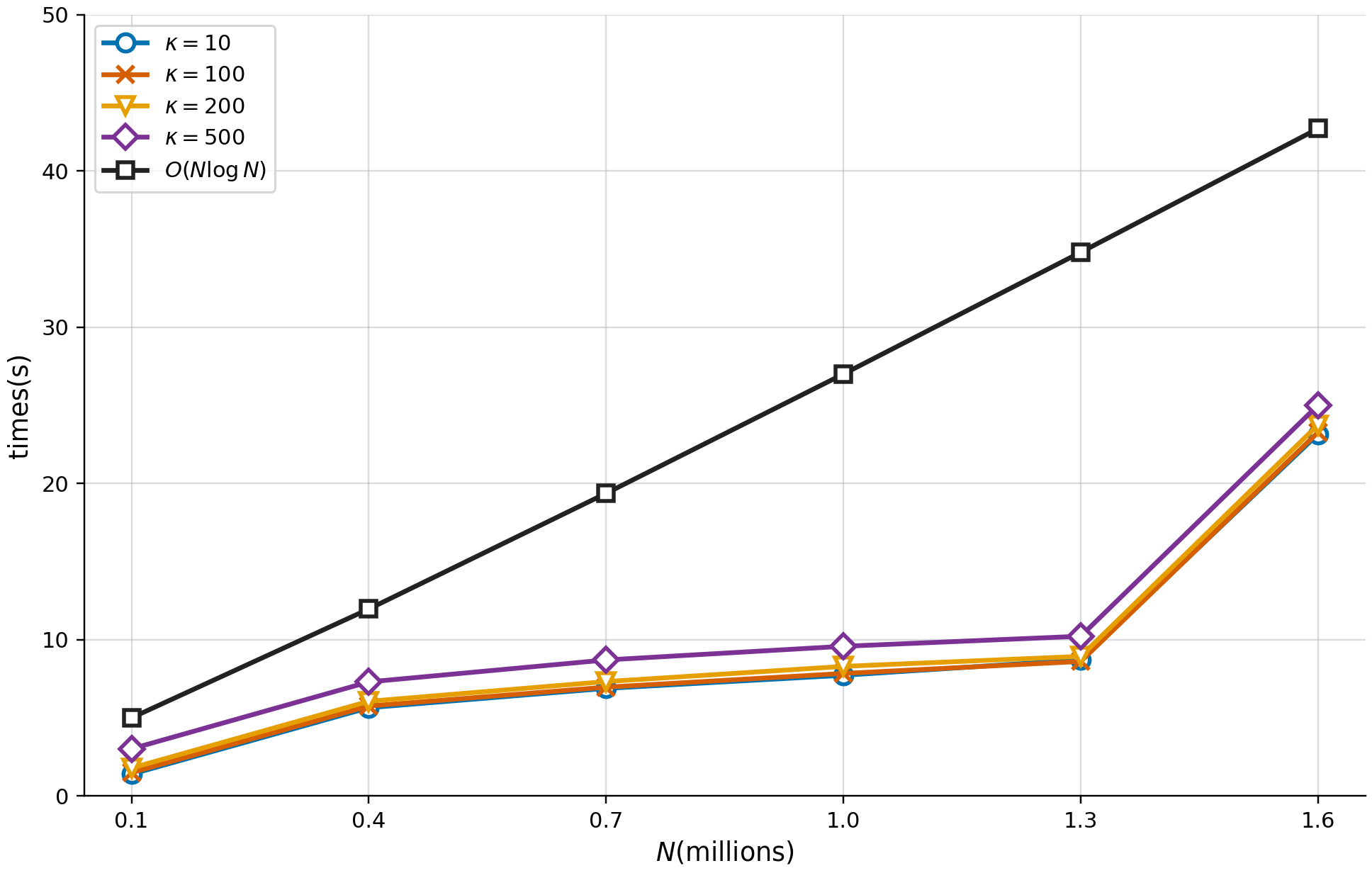}
			\caption{CPU time versus $N$}
			\label{4-9}
		\end{minipage}
		}
		\vspace{-15pt}
	\end{figure}

	To assess the accuracy and computational cost of induced-field evaluation, we distribute $N$ source points randomly in a unit square of side length $L=1$ and test the efficiency of the proposed WBFMM at four wavenumbers, $\kappa\in\{10,100,200,500\}$. Figure~\ref{4-8} reports the CPU time for prescribed accuracy from $10^{-12}$ to $10^{-4}$ with fixed  $N=10^6$; Fig.~\ref{4-9} reports the CPU time for $10^5\le N\le 1.6\times10^6$ with the accuracy fixed at $10^{-5}$. At fixed $N$, the CPU time decreases as the tolerance is relaxed. With the accuracy fixed, the results show that the computational cost is $O(N\log N)$ which is the same as that of the classical WBFMM for the free-space problem. 
	
	\subsection{Accuracy and efficiency of the FMM-accelerated boundary integral method}
	In this subsection, we present two numerical examples involving twenty obstacles of various shapes in the upper half-plane. Taking $L=5$ as the reference length, we characterize the problem size by the number of wavelengths $L/\lambda=\kappa L/(2\pi)$, where $\lambda=2\pi/\kappa$.

	In both examples, we use the collocation discretization presented in section 2 and the WBFMM-accelerated GMRES with a stopping tolerance of $10^{-8}$.
	
	\noindent \textbf{Example 1.} We first test the accuracy of the proposed method using the scattering problem \eqref{PlaneWaveScatteringProblem} with the exact solution given by
	\begin{equation*}
		G_\kappa^{\eta}(\bm x,\bm y)
		= \frac{\ri}{4}H_0^{(1)}(\kappa|\bm x-\bm y|)
		+ G^{\eta}(\bm x,\bm y), \qquad x_2>0,
	\end{equation*}
	where $\eta=2.0$ and $\bm y=(2.6,2.74)$. 
	
\begin{figure}[htbp!]
		\vspace{-7.5pt}
		\centering
		\begin{subfigure}{0.28\linewidth}
			\centering
			\includegraphics[width=\linewidth]{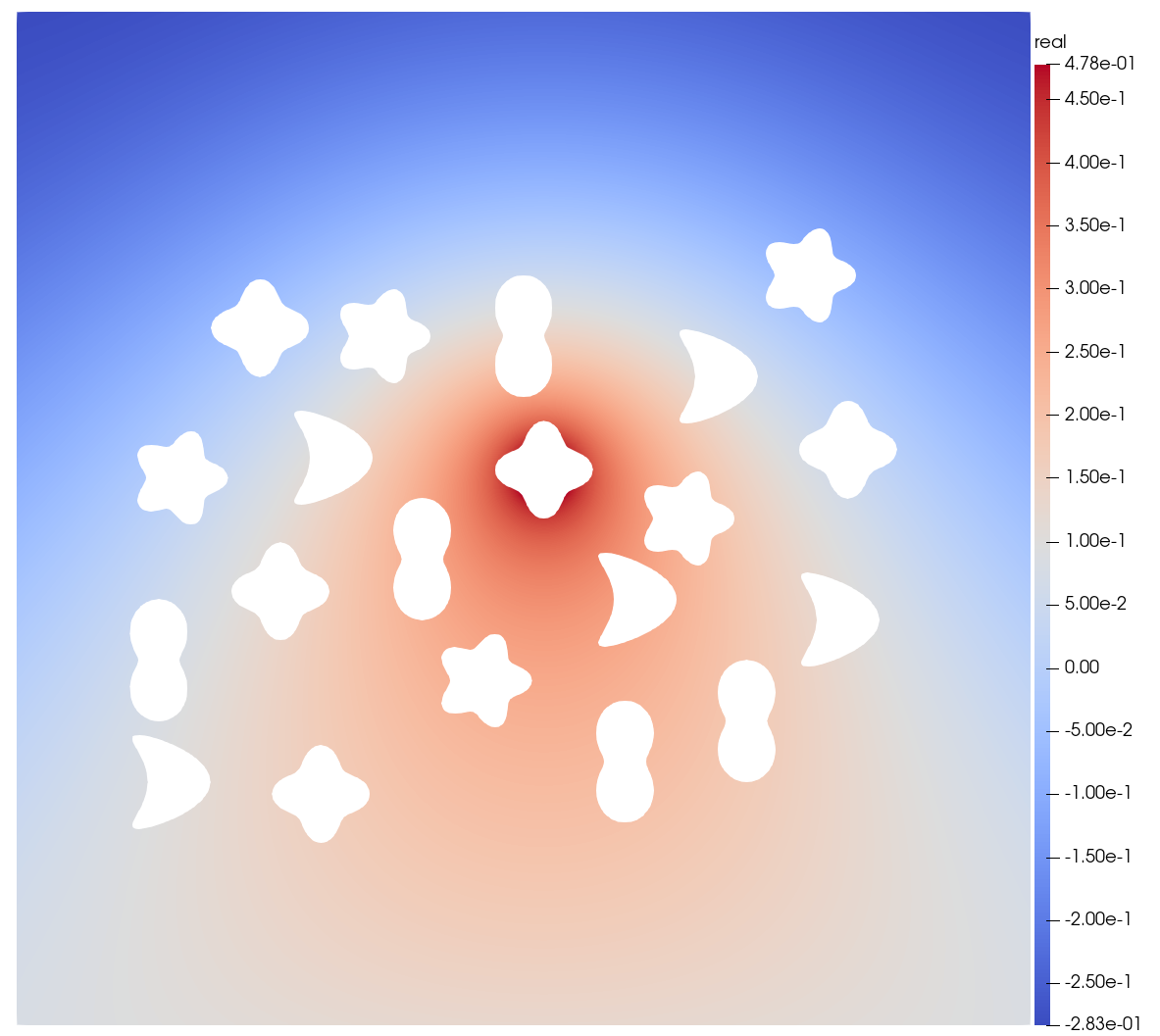}
			\caption{$\kappa=0.2\pi$}
		\end{subfigure}
		\hfill
		\begin{subfigure}{0.28\linewidth}
			\centering
			\includegraphics[width=\linewidth]{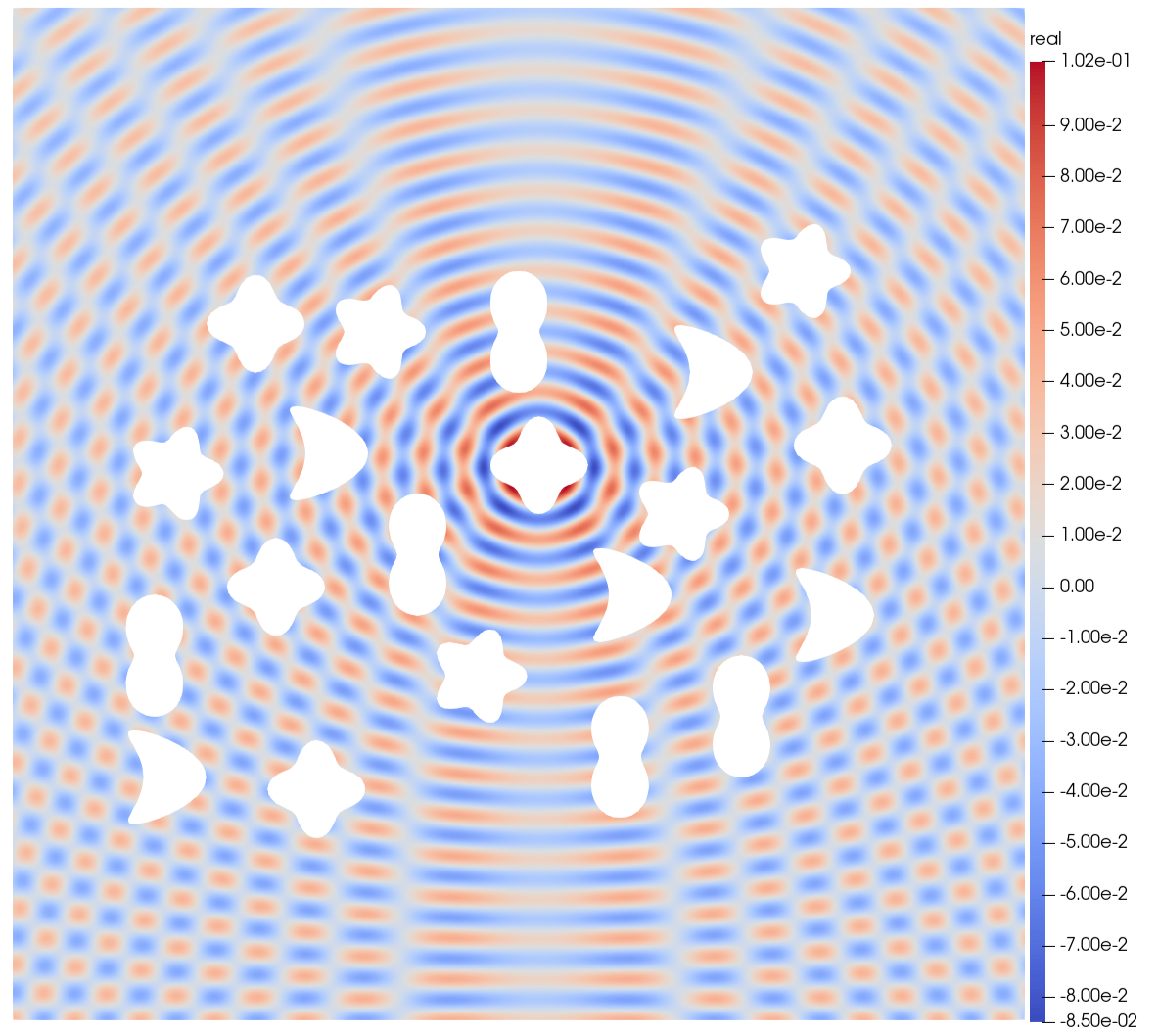}
			\caption{$\kappa=10\pi$}
		\end{subfigure}
		\hfill
		\begin{subfigure}{0.28\linewidth}
			\centering
			\begin{overpic}[width=\linewidth]{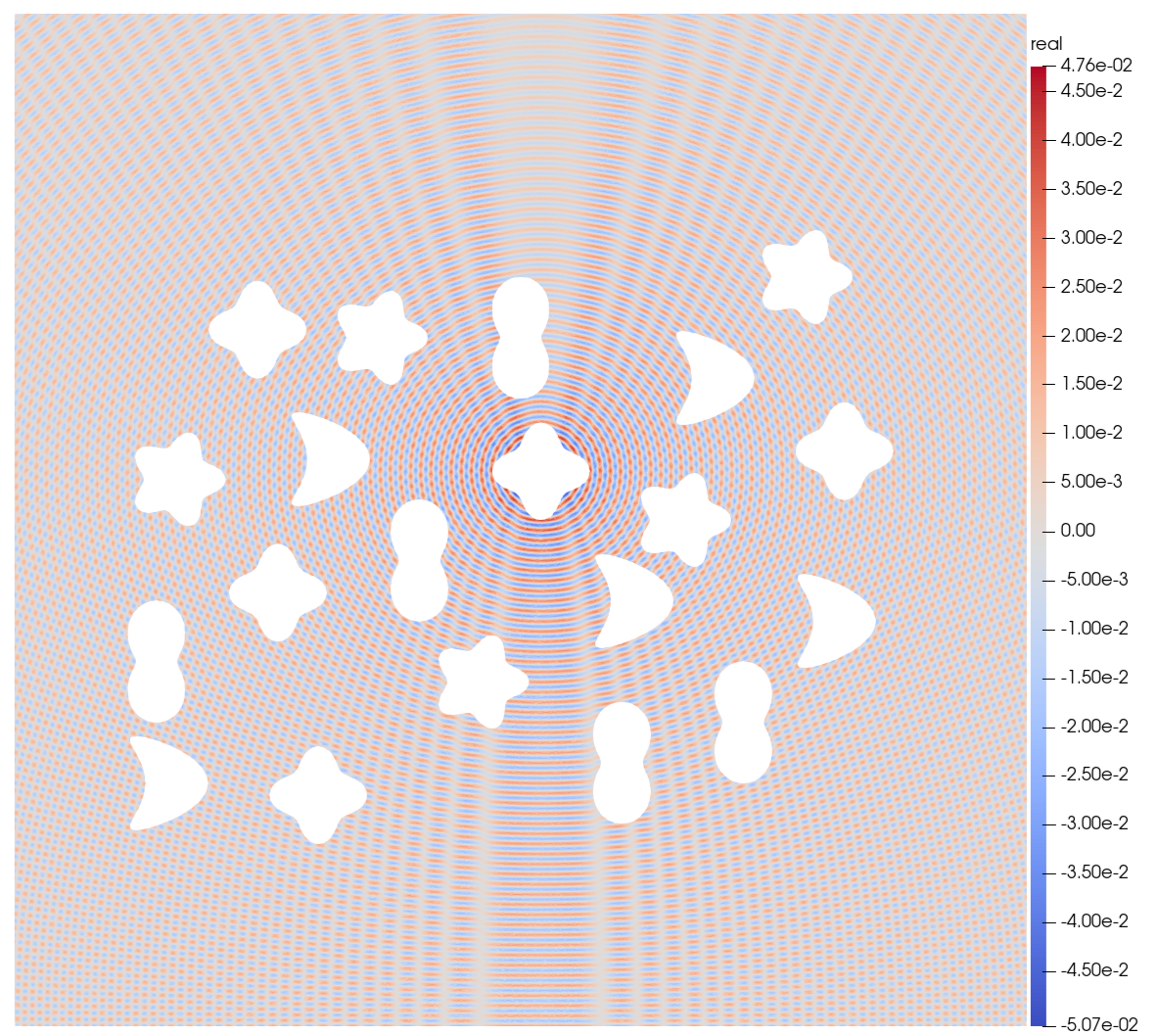}
				\put(37,42){
					\begin{tikzpicture}[scale=0.0075]
						\draw[black, thick, dashed, line width=1pt] 
						(0,0) rectangle (77,74);
					\end{tikzpicture}
				}
				\put(70,4){\fbox{\includegraphics[width=0.1\linewidth]{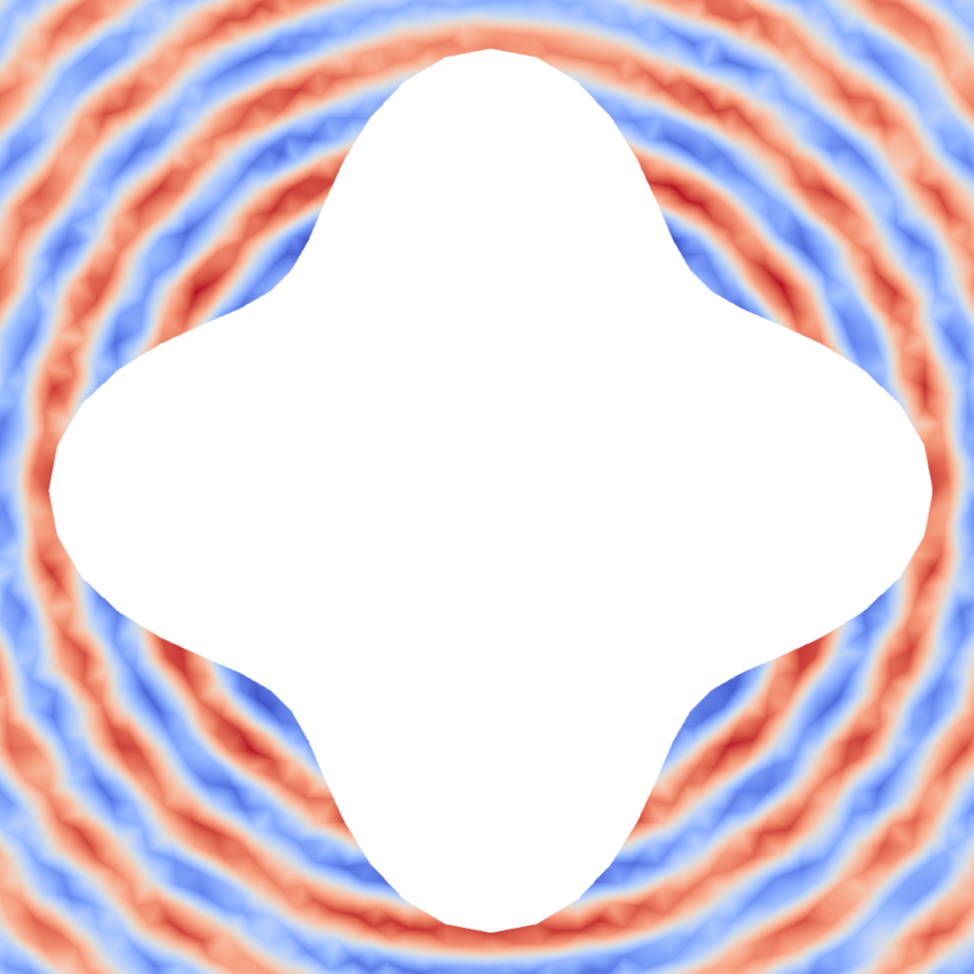}}}
			\end{overpic}
			\caption{$\kappa=40\pi$}
		\end{subfigure}
		\vspace{-7.5pt}
		\caption{Results of the calculation under four different wave numbers $\kappa$.}
		\label{5.3-6}
		\vspace{-35pt}
	\end{figure}

	We consider three wavenumbers, $\kappa=0.2\pi$, $10\pi$,
	and $40\pi$, corresponding to $0.5$, $25$, and $100$ wavelengths over the reference length $L$, respectively. Figure~\ref{5.3-6} displays the real parts of the corresponding wave fields, while Table~\ref{tab1} reports the $L^\infty$	and $L^2$ errors and the observed convergence orders under successive mesh refinements. As expected, the errors increase	with the wavenumber for a fixed spatial discretization. Nevertheless, first-order convergence in both norms is consistently observed for all three wavenumbers, in agreement with the expected convergence rate of the piecewise constant collocation method. These results
	demonstrate the accuracy of the proposed method over a wide range of frequencies.
	
	\begin{table}[htbp!]
		\vspace{-10pt}
		\centering
		\caption{The $L_\infty$ and $L_2$ errors for different wavenumbers $\kappa$.}
		\label{tab1}
		\renewcommand{\arraystretch}{0.77}
		\setlength{\aboverulesep}{0.3ex}
		\setlength{\belowrulesep}{0.3ex}
		\begin{tabular}{cccccc}
			\toprule
			$\kappa$ & N 
			& $\lVert u-u_h\rVert_{\infty}$ & Order
			& $\lVert u-u_h\rVert_{2}$ & Order \\
			\midrule
			\multirow{4}{*}{$0.2\pi$}
			& 100000 & 1.078e-04    & --   & 7.661e-06 & --   \\
			& 200000 & 5.401e-05  & 1.00 & 3.830e-06 & 1.00 \\
			& 400000 & 2.707e-05  & 1.00 & 1.929e-06 & 0.99 \\
			& 800000 & 1.358e-05  & 1.00 & 9.674e-07 & 1.00 \\
			\midrule
			\multirow{4}{*}{$10\pi$}
			& 100000 & 3.364e-03  & --   & 2.205e-04 & --   \\
			& 200000 & 1.690e-03  & 0.99 & 1.102e-04 & 1.00 \\
			& 400000 & 8.373e-04  & 1.01 & 5.497e-05 & 1.00 \\
			& 800000 & 4.217e-04  & 0.99 & 2.768e-05 & 0.99 \\
			\midrule
			\multirow{4}{*}{$40\pi$}
			& 100000 & 5.143e-03  & --   & 3.856e-04 & --   \\
			& 200000 & 2.572e-03  & 1.00 & 1.928e-04 & 1.00 \\
			& 400000 & 1.281e-03  & 1.01 & 9.596e-05 & 1.01 \\
			& 800000 & 6.367e-04  & 1.01 & 4.774e-05 & 1.01 \\
			\bottomrule
		\end{tabular}
	\end{table}
	
\begin{figure}[htbp!]
		\centering
		\begin{subfigure}{0.28\linewidth}
			\centering
			\includegraphics[width=\linewidth]{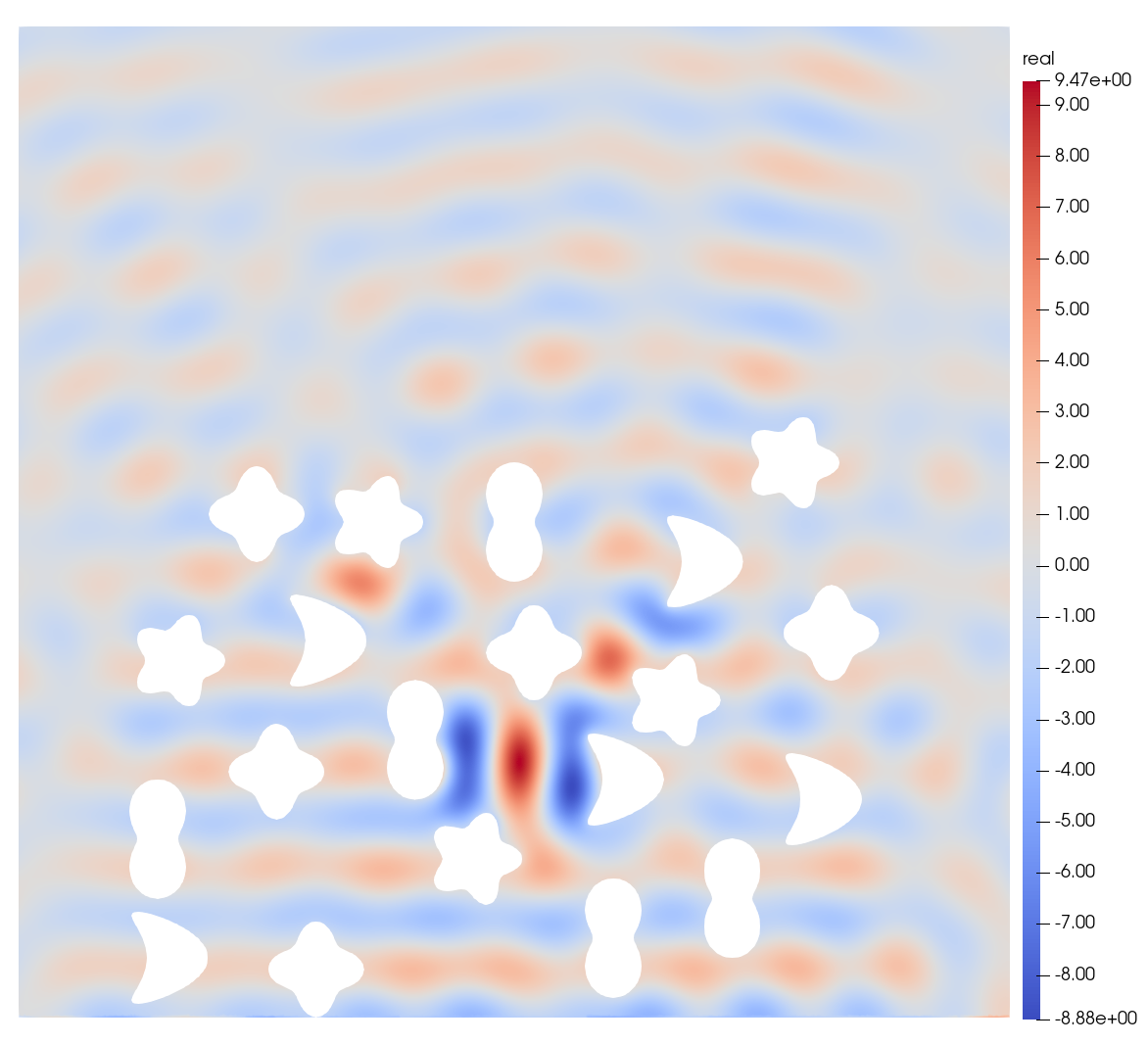}
			\caption{$\kappa=4\pi$}
		\end{subfigure}
		\hfill
		\begin{subfigure}{0.28\linewidth}
			\centering
			\includegraphics[width=\linewidth]{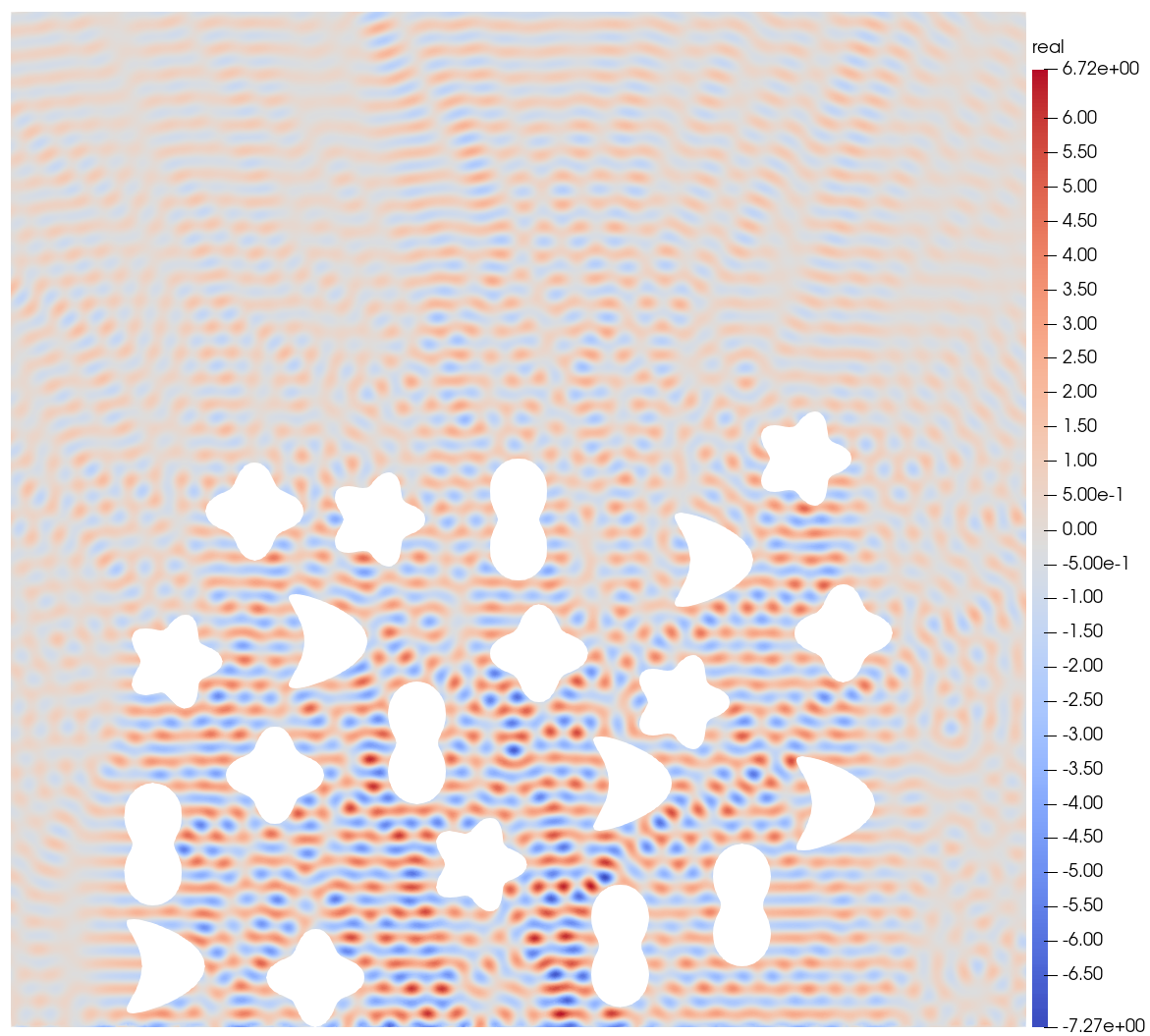}
			\caption{$\kappa=16\pi$}
		\end{subfigure}
		\hfill
		\begin{subfigure}{0.28\linewidth}
			\centering
			\begin{overpic}[width=\linewidth]{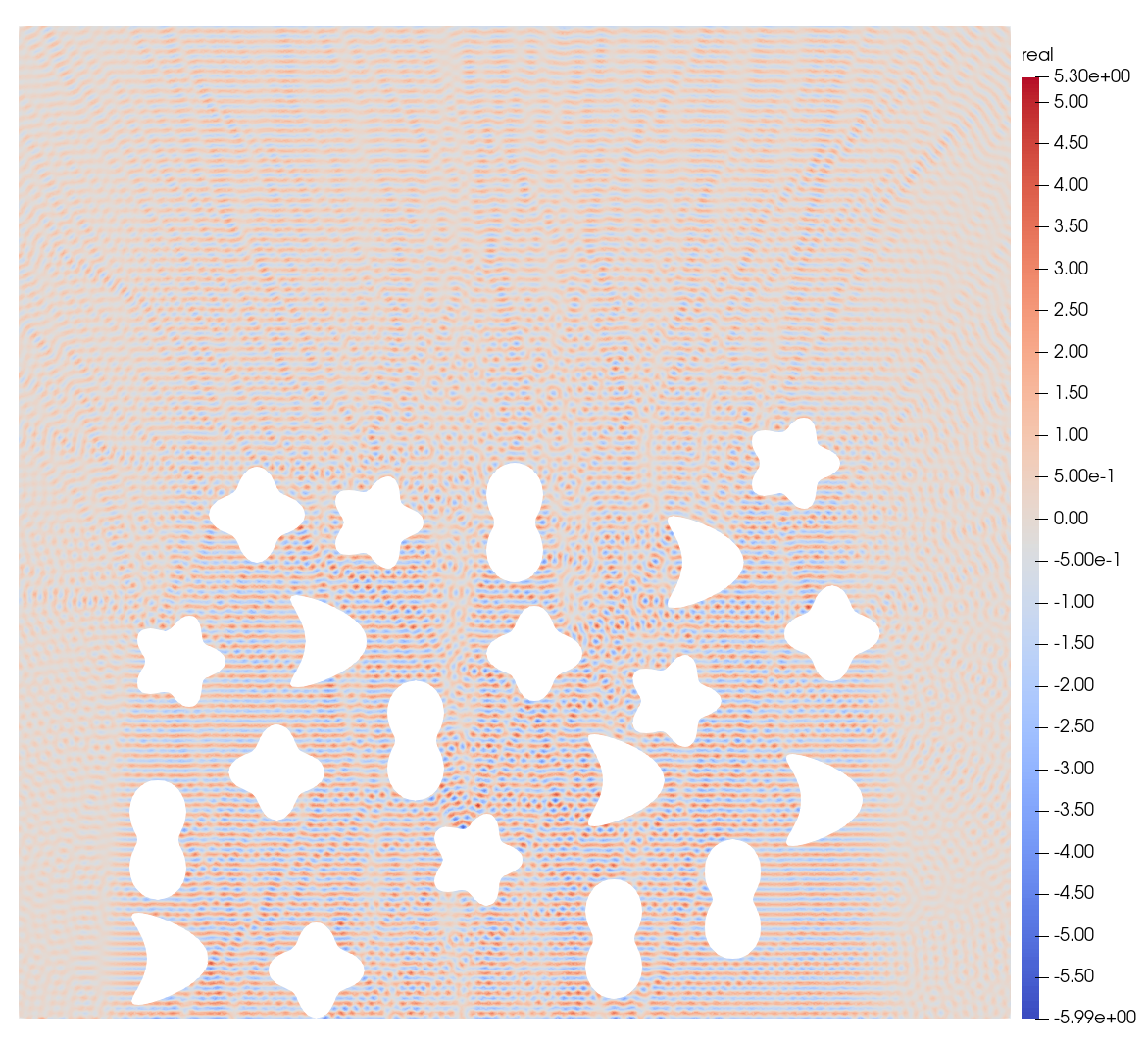}
				\put(37,27){
					\begin{tikzpicture}[scale=0.0075]
						\draw[black, dashed, line width=1pt]
						(0,0) rectangle (78,75);
					\end{tikzpicture}
				}
				\put(60,65){\fbox{\includegraphics[width=0.14\linewidth]{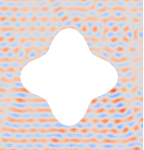}}}
			\end{overpic}
			\caption{$\kappa=40\pi$}
		\end{subfigure}
		\begin{subfigure}{0.28\linewidth}
			\centering
			\includegraphics[width=\linewidth]{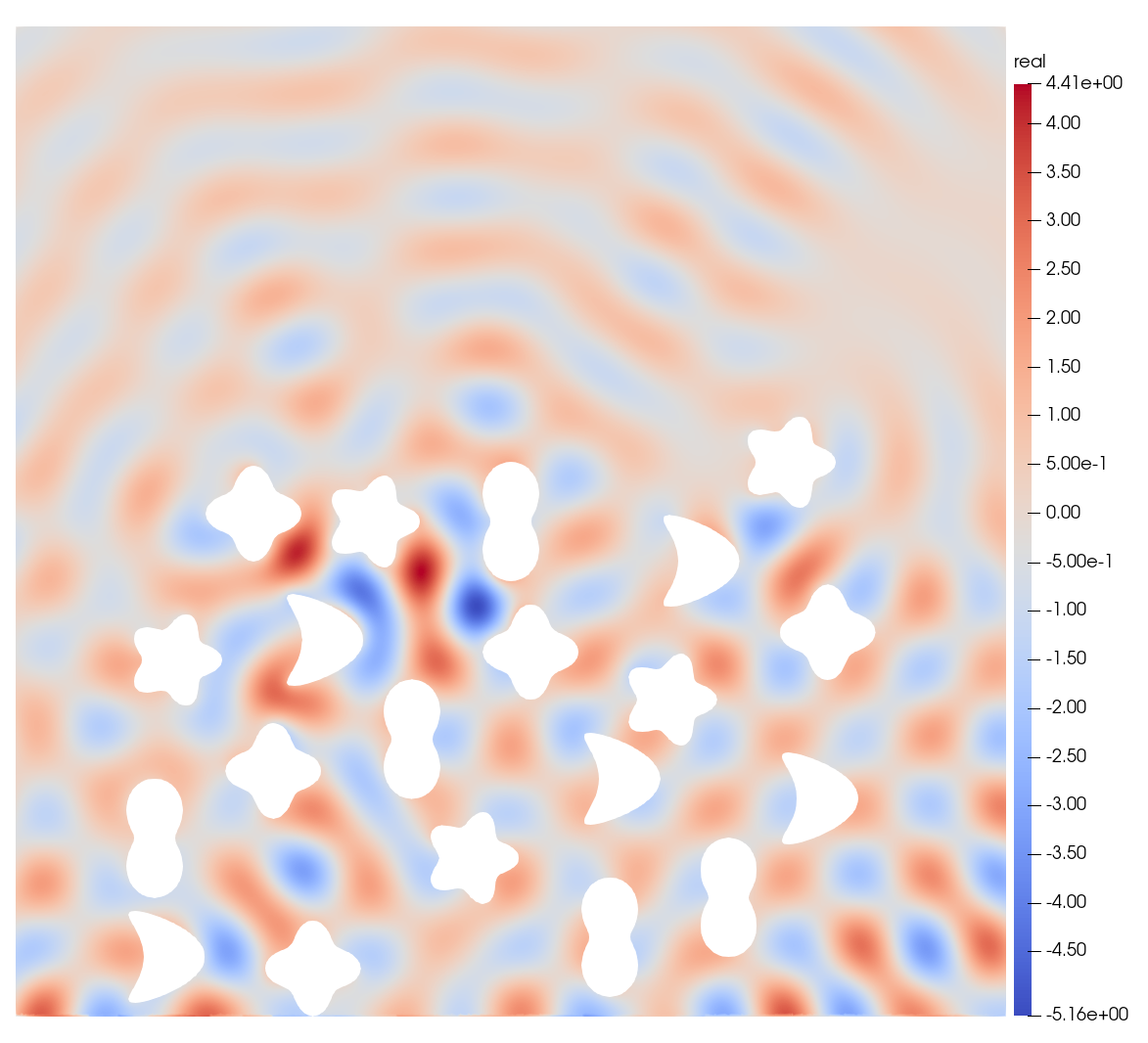}
			\caption{$\kappa=4\pi$}
		\end{subfigure}
		\hfill
		\begin{subfigure}{0.28\linewidth}
			\centering
			\includegraphics[width=\linewidth]{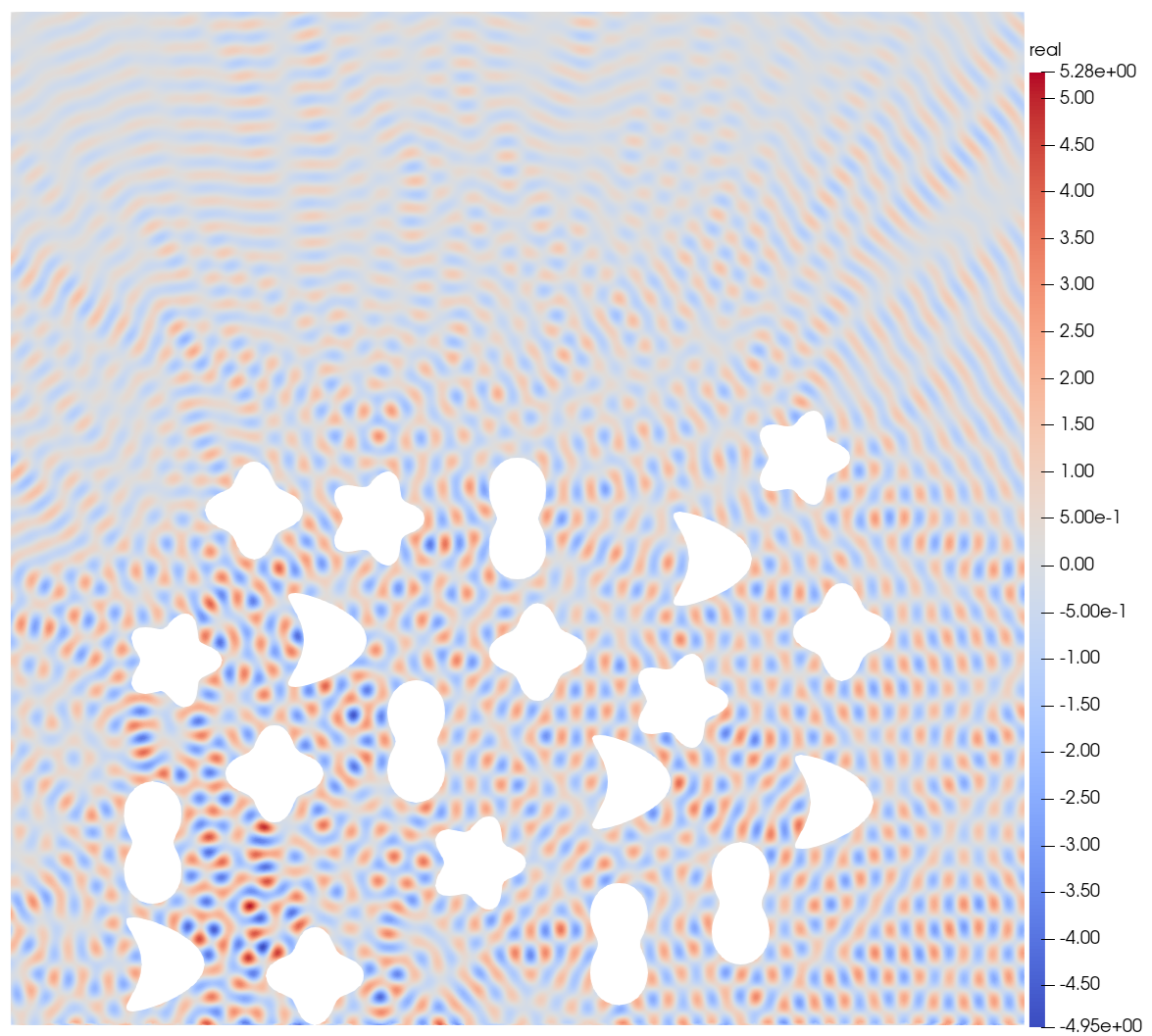}
			\caption{$\kappa=16\pi$}
		\end{subfigure}
		\hfill
		\begin{subfigure}{0.28\linewidth}
			\centering
			\begin{overpic}[width=\linewidth]{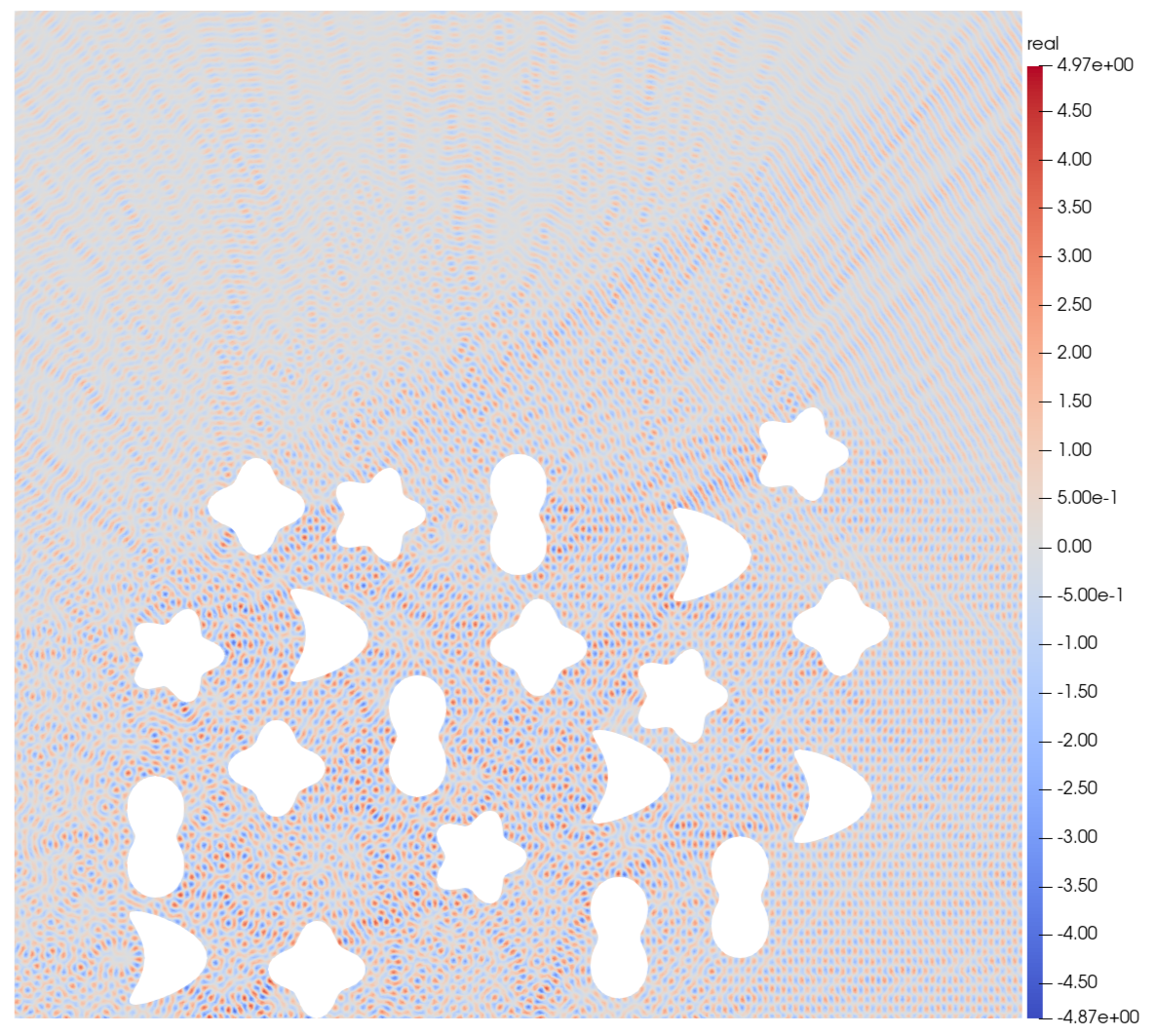}
				\put(6,26){
					\begin{tikzpicture}[scale=0.0075]
						\draw[black, dashed, line width=1pt]
						(0,0) rectangle (77,72);
					\end{tikzpicture}
				}
				\put(60,65){\fbox{\includegraphics[width=0.17\linewidth]{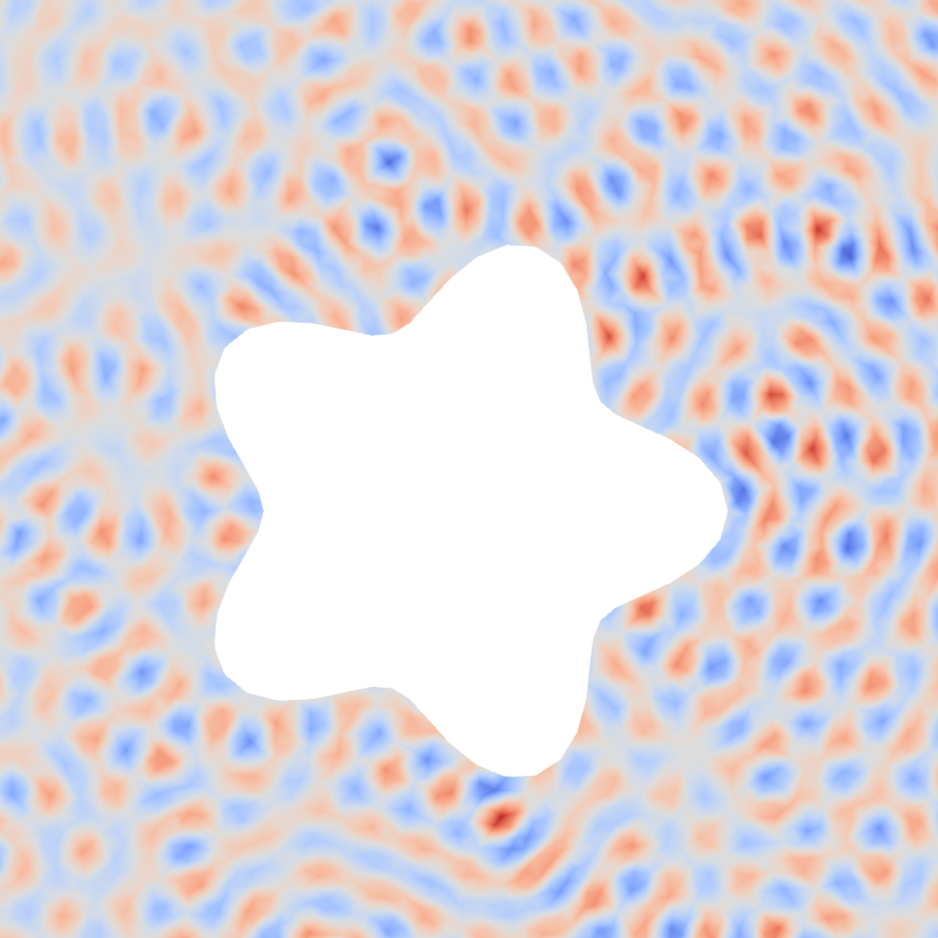}}}
			\end{overpic}
			\caption{$\kappa=40\pi$}
		\end{subfigure}
		\vspace{-7.5pt}
		\caption{Real parts of the scattering fields for plane-wave incidence with two incident angles. The first row shows the normal incidence, $\theta=0$; while the second row shows oblique incidence, $\theta=\pi/4$.}
		\label{plane_wave_fields}
		\vspace{-15pt}
	\end{figure}

	\noindent \textbf{Example 2.}
	In this example, we consider the scattering problem \eqref{PlaneWaveScatteringProblem} with the obstacle configuration placed in close proximity to the interface. The entire obstacle configuration used in Example 1 is translated vertically downward to achieve a minimum separation of $10^{-3}$ from the interface $x_2=0$. The incident plane wave is given by
	\begin{equation*}
		u^{\mathrm{inc}}(\bm x)
		= e^{\ri\kappa\bm d\cdot\bm x}, \qquad
		\bm d=(\sin\theta,-\cos\theta),
	\end{equation*}
	where $\theta$ denotes the angle of incidence measured from the downward normal to the interface. Incidence angle $\theta=0, \pi/4$ are tested. For both angles of incidence, the numerical experiments are performed at $\kappa=4\pi$, $16\pi$, and $40\pi$,
	corresponding to $10$, $40$, and $100$ wavelengths. The real parts of the scattering fields for normal and oblique incidence are depicted in Fig.~\ref{plane_wave_fields}, illustrating the scattering patterns at different frequencies and angles of incidence in the presence of near-interface interactions.
	
	\vskip 10pt
	\noindent{\large\bf Conclusion and future work}
	\vskip 10pt
	
	This paper proposes a WBFMM for the Helmholtz equation in the upper half-plane and applies the WBFMM to solve high-frequency scattering problems in this domain, verifying the algorithm’s efficiency and numerical accuracy over a broad frequency range. The study provides a robust foundation for the efficient computation of wave-physics problems in layered media. Future work will focus on extending the algorithm to high-frequency scattering problems in multilayer media, enhancing its versatility across different physical scenarios, and improving its stability characteristics, particularly for high-frequency applications in which the FMM has proven computationally efficient. These advancements would significantly broaden the applicability of the proposed method to real-world electromagnetic and acoustic scattering problems.
	
	\begin{appendices}
		\section{A proof of lemma \ref{Hnmonotonicity}}
		\begin{proof}
			The first bound and the monotonicity properties are well known (cf.~\cite{olver2010nist,meng2023explicit}).
			Here, we only prove the second bound with an explicit constant.
			By the monotonicity of
			$|H_n(z)|$ and Nicholson's integral formula, we have
			\[
			|H_n(z)|^2\le |H_n(n-1)|^2=\frac{8}{\pi^2}\int_0^\infty K_0(2(n-1)\sinh t)\cosh(2nt)\,dt,
			\]
			for all $z\geq n-1$. Using inequalities
			\[
			K_0(s)\le\sqrt{\frac{\pi}{2s}}e^{-s},\quad\sinh t\ge t+\frac{t^3}{6},
			\quad
			\cosh(2nt)\le e^{2nt},\quad{\rm if}\;\; t>0,
			\]
			we obtain
			\begin{equation}\label{Hankelest}
				|H_n(z)|^2\le\frac{4}{\pi^{\frac{3}{2}}\sqrt {n-1}}
				\int_0^\infty t^{-\frac{1}{2}}e^{2t-\frac{(n-1)t^3}{3}}\,dt.
			\end{equation}
			For $t>0$, $n\geq 2$, we have
			\[
			2t-\frac{(n-1)t^3}{6}\le\frac{8}{3\sqrt{n-1}}\le\frac{8}{3}.
			\]
			Substituting into \eqref{Hankelest} gives
			\[
			\begin{aligned}
				|H_n(z)|^2
				&\le
				\frac{4e^{\frac{8}{3}}}{\pi^{\frac{3}{2}}\sqrt{n-1}}
				\int_0^\infty t^{-\frac{1}{2}}e^{-\frac{(n-1)t^3}{6}}\,dt=
				\frac{4e^{\frac{8}{3}}6^{\frac{1}{6}}\Gamma\left(\frac{1}{6}\right)}{3\pi^{\frac{3}{2}}}
				(n-1)^{-\frac{2}{3}}.
			\end{aligned}
			\]
			Finally, using the inequality $n-1\ge \frac{n}{2}$ for all $n\geq 2$, we obtain
			\[
			|H_n(z)|
			\le
			\left(\frac{4e^{\frac{8}{3}}6^{\frac{1}{6}}\Gamma\left(\frac{1}{6}\right)}{3\pi^{\frac{3}{2}}}
			\right)^{\frac{1}{2}}2^{\frac{1}{3}}n^{-\frac{1}{3}}<7n^{-\frac{1}{3}}.
			\]
		\end{proof}
		\section{A proof of lemma \ref{lem:common-line-tail}}
		\begin{proof}
			From Lemma~\ref{Hnestimate2},  we have
			\begin{equation}\label{hankelasmptotics}
				\mathcal H_{m}^{\pm}(\kappa,\bm x(\alpha))e^{\ri\eta\alpha}=\sqrt{\frac{2}{\pi }}[\kappa\rho(\alpha)]^{-\frac{1}{2}}e^{\ri\Phi_m^{\pm}(\alpha)}(1+R_1(m,\kappa \rho(\alpha))),
			\end{equation}
			where $(\rho(\alpha),\theta(\alpha))$ is the polar coordinates of $\bm x(\alpha)$ and
			\[
			\Phi_m^{\pm}(\alpha)=\kappa\rho(\alpha)\pm m\theta(\alpha)+\eta\alpha-\frac{m\pi}{2}-\frac{\pi}{4}.
			\]
			Apparently, $\rho(\alpha)=\sqrt{x_1^2+(x_2+\alpha)^2}$ is strictly increasing for $\alpha\in[A(p),\infty)$ and we  have $\rho(\alpha)\ge\alpha$ due to assumptions $x_2\ge0$ and $p\ge\kappa |\bm x|+1$. 
			Define
			\begin{equation*}
				B(p):=A(p^2+1)=\sqrt{\frac{p^4}{\kappa^2}-x_1^2}-x_2,
			\end{equation*}
			we calculate that
			\begin{equation}\label{rhobound}
				\rho(A(p))=\frac{p-1}{\kappa},\quad \rho(B(p))=\frac{p^2}{\kappa}
			\end{equation} 
			Together with the monotonicity of $\rho(\alpha)$ and the fact $B(p)\leq \rho(B(p))$, we obtain
			\begin{equation}\label{remainderbound}
				|R_1(m,\kappa \rho(\alpha))|\le\frac{|4m^2-1|}{4\kappa\rho(\alpha)}e^{\frac{|4m^2-1|}{4\kappa\rho(\alpha)}}\leq \frac{p^2}{\kappa\rho(\alpha)}e^{\frac{p^2}{\kappa\rho(B(p))}}= \frac{ep^2}{\kappa \rho(\alpha)}
			\end{equation}
			for all $\alpha\geq B(p)$ and $|m|\leq p$. Therefore, a tight estimate for  the integral  on  $[B(p),\infty)$ could be obtained.
			Inspired  by this observation,  we split the integral into two parts
			\begin{equation*}
				\int_{A(p)}^{\infty}\mathcal H_{m}^{\pm}(\kappa,\bm x(\alpha))e^{\ri\eta\alpha}\,\mathrm{d}\alpha=\Big(\int_{A(p)}^{B(p)}+\int_{B(p)}^{\infty}\Big)\mathcal H_{m}^{\pm}(\kappa,\bm x(\alpha))e^{\ri\eta\alpha}\,\mathrm{d}\alpha.
			\end{equation*}
			Due to the fact
			$$
			\kappa\rho(\alpha)\geq\kappa\rho(A(p))=p-1,\quad\forall \alpha\geq A(p).
			$$
			the first part can be estimated  as  follows
			\begin{equation} \label{eq:common-middle}
				\begin{split}
					\Big|\int_{A(p)}^{B(p)}\mathcal H_{m}^{\pm}(\kappa,\bm x(\alpha))e^{\ri\eta\alpha}\,\mathrm d\alpha\Big|\leq&\int_{A(p)}^{B(p)}| H_{p}(\kappa\rho(\alpha))|\,\mathrm d\alpha
					\le 7p^{-\frac{1}{3}}B(p)\le\frac{7}{\kappa}p^{\frac{5}{3}},
				\end{split}
			\end{equation}
			by using Lemmas \ref{Hnmonotonicity}.
			
			Next, we consider the second part. From \eqref{hankelasmptotics}, we have
			\begin{equation}\label{infinitypart}
				\int_{B(p)}^{\infty}\mathcal H_{m}^{\pm}(\kappa,\bm x(\alpha))e^{\ri\eta\alpha}\,\mathrm{d}\alpha
				=\sqrt{\frac{2}{\pi }}\int_{B(p)}^{\infty}\psi(\alpha)e^{\ri\Phi_m^{\pm}(\alpha)}(1+R_1(m,\kappa \rho(\alpha)))\,\mathrm{d}\alpha.
			\end{equation}
			where the notation $\psi(\alpha)=[\kappa\rho(\alpha)]^{-\frac{1}{2}}$ is used  for brevity. Recalling assumptions $p\geq \kappa|\bm x|+1$ and \eqref{rhobound},  we calculate that
			\[
			\rho'(\alpha)=\sqrt{1-\left(\frac{x_1}{\rho(\alpha)}\right)^2}\ge \sqrt{1-\left(\frac{x_1}{\rho(B(p))}\right)^2}\ge \sqrt{1-\left(\frac{p-1}{p^2}\right)^2}\geq \frac{\sqrt{2}}{2},
			\]
			for all $\alpha\geq B(p)$. Therefore, \eqref{remainderbound} gives
			\begin{equation}\label{eq:common-far-remainder}
				\begin{aligned}
					\int_{B(p)}^{\infty}&\psi(\alpha)\left|R_1(m,\kappa |\bm   x(\alpha)|)\right| \mathrm{d}\alpha
					\le ep^2\int_{B(p)}^{\infty}(\kappa \rho(\alpha))^{-\frac{3}{2}} \mathrm{d}\alpha \\
					=&ep^2 \int_{B(p)}^{\infty} (\kappa \rho(\alpha))^{-\frac{3}{2}}\dfrac{\mathrm{d}(\kappa \rho(\alpha))}{(\kappa \rho(\alpha))'}
					\le \frac{\sqrt{2}e\, p^2}{\kappa} \int_{p^2}^{\infty} u^{-\frac{3}{2}}\mathrm{d}u 
					=\frac{2\sqrt{2}ep}{\kappa}.
				\end{aligned}
			\end{equation}
			On the other hand, given any $T>B(p)$, integration by parts  gives
			\begin{align}\label{infinityintegral}
				\int_{B(p)}^T\psi(\alpha) e^{\ri\Phi_m^{\pm}(\alpha)}\,\mathrm d\alpha
				=\frac{\psi(\alpha) e^{\ri\Phi_m^{\pm}(\alpha)}}{\ri(\Phi_m^{\pm})'(\alpha)}\Big|_{B(p)}^T-\int_{B(p)}^Te^{\ri\Phi_m^{\pm}(\alpha)}\left(\frac{\psi(\alpha)}{\ri(\Phi_m^{\pm})'(\alpha)}\right)'\,\mathrm d\alpha
			\end{align}
			For $\alpha\geq B(p)$, the derivatives $(\Phi_m^{\pm})'(\alpha)$  and $(\Phi_m^{\pm})''(\alpha)$ are bounded. In fact, direct calculation gives
			\begin{equation*}
				\begin{split}
					&(\Phi_m^{\pm})'(\alpha)=\kappa\rho'(\alpha)\pm m\theta'(\alpha)+\eta=\kappa\frac{x_2+\alpha}{\rho(\alpha)}\pm\frac{mx_1}{\rho(\alpha)^2}+\eta.\\
					&(\Phi_m^{\pm})''(\alpha)=\kappa\rho''(\alpha)\pm m\theta''(\alpha)=\kappa\Big[
					\frac{1}{\rho(\alpha)}-\frac{(x_2+\alpha)^2}{\rho(\alpha)^3}\Big]\mp \frac{2mx_1(x_2+\alpha)}{\rho(\alpha)^4}.
				\end{split}
			\end{equation*}
			Using $|x_1|\le|\bm x|<\frac{p}{\kappa}$ and $\rho(\alpha)\ge\rho(B(p))=\frac{p^2}{\kappa}$ for $\alpha\in [B(p),\infty)$, we obtain
			\begin{equation}\label{derivativebound}
				\begin{split}
					&|(\Phi_m^{\pm})'(\alpha)-(\kappa+\eta)|
					=\left|\frac{-\kappa x_1^2}{\rho(\alpha)(\rho(\alpha)+x_2+\alpha)}\pm\frac{mx_1}{\rho(\alpha)^2}\right|
					\le\frac{2\kappa}{p^2}\le\frac{\kappa+\eta}{2},\\
					&|(\Phi_m^{\pm})''(\alpha)|=\Big|\frac{\kappa x_1^2}{\rho(\alpha)^3}\mp\frac{2mx_1(x_2+\alpha)}{\rho(\alpha)^4}\Big|\le\frac{\kappa x_1^2+2p|x_1|}{\rho(\alpha)^3}\le\frac{3p^2}{\kappa \rho(\alpha)^3}.
				\end{split}
			\end{equation}
			Here,  the fact $p\geq 2$ is  used to give the first estimate.  
			In particular, a lower bound $|(\Phi_m^{\pm})'(\alpha)|\ge\frac{\kappa+\eta}{2}$ is obtained for all $\alpha\in [B(p),\infty)$. Therefore,  we have the following estimates:
			\begin{equation}\label{secondpartest1}
				\begin{split}
					\left|\frac{\psi(\alpha)e^{\ri\Phi_m^{\pm}(\alpha)}}{\ri(\Phi_m^{\pm})'(\alpha)}\Big|_{B(p)}^T\right|\leq&\left|\frac{\psi(T)e^{\ri\Phi_m^{\pm}(T)}}{\ri(\Phi_m^{\pm})'(T)}\right|+\left|\frac{\psi(B(p))e^{\ri\Phi_m^{\pm}(B(p))}}{\ri(\Phi_m^{\pm})'(B(p))}\right|\\
					\leq&\frac{2}{\kappa+\eta}[\psi(B(p))+\psi(T)],
				\end{split}
			\end{equation}
			and
			\begin{equation}
				\begin{split}
					\left|\int_{B(p)}^Te^{\ri\Phi_m^{\pm}(\alpha)}\left(\frac{\psi(\alpha)}{\ri(\Phi_m^{\pm})'(\alpha)}\right)'\,\mathrm d\alpha\right|\le&\int_{B(p)}^{T}\Big[\frac{|\psi'(\alpha)|}{\left|(\Phi_m^{\pm})'(\alpha)\right|} + \frac{\psi(\alpha)\left|(\Phi_m^{\pm})''\right|}{\left|(\Phi_m^{\pm})'\right|^2}\Big]\,\mathrm d\alpha\\
					\leq& \int_{B(p)}^{T}\frac{2\left|\psi'(\alpha)\right|}{\kappa+\eta} + \frac{4\psi(\alpha)\left|(\Phi_m^{\pm})''\right|}{(\kappa+\eta)^2} \,\mathrm d\alpha.
				\end{split}
			\end{equation}
			From the definition of $\psi(\alpha)$, we can see that $\psi(\alpha)$ is monotonically decreasing as $\rho(\alpha)$ is  monotonically increasing for $\alpha>0$. Then,
			\begin{equation}
				\int_{B(p)}^{T} \left|\psi'(\alpha)\right| \mathrm{d}\alpha=-\int_{B(p)}^{T} \psi'(\alpha)\mathrm{d}\alpha
				= \bigl(\psi(B(p))-\psi(T)\bigr).
			\end{equation}
			Mimicking the calculation in  \eqref{eq:common-far-remainder} and using the  bound  of $\psi(\alpha)$  and $\Phi_m''(\alpha)$,  we  obtain
			\begin{equation}\label{secondpartest3}
				\int_{B(p)}^T \psi(\alpha)|(\Phi_m^{\pm})''(\alpha)|\,\mathrm d\alpha\leq3\kappa^2p^2\int_{B(p)}^T [\kappa\rho(\alpha)]^{-\frac{7}{2}}\,\mathrm d\alpha
				\le\frac{6\sqrt{2}\kappa}{5}p^{-3}.
			\end{equation}
			Using the estimates \eqref{secondpartest1}-\eqref{secondpartest3}  with equation \eqref{infinityintegral}, and letting $T\rightarrow \infty$ gives
			\begin{equation}\label{secondpartprinciple}
				\left|\sqrt{\frac{2}{\pi }}\int_{B(p)}^{\infty}[\kappa\rho(\alpha)]^{-\frac{1}{2}} e^{\ri\Phi_m^{\pm}(\alpha)}\,\mathrm d\alpha\right|\leq \frac{4\sqrt{2}}{\sqrt{\pi}(\kappa+\eta)}p^{-1}+\frac{48\kappa}{5\sqrt{\pi}(\kappa+\eta)^2}p^{-3}.
			\end{equation}
			Using estimates \eqref{eq:common-far-remainder} and \eqref{secondpartprinciple} with the equation \eqref{infinitypart}, we obtain
			\begin{equation}\label{secondpartest}
				\left|\int_{B(p)}^{\infty}\mathcal H_{m}^{\pm}(\kappa,\bm x(\alpha))e^{\ri\eta\alpha}\,\mathrm{d}\alpha\right|\leq\frac{4e}{\sqrt{\pi}\kappa}p+\frac{4\sqrt{2}}{\sqrt{\pi}(\kappa+\eta)}p^{-1}+\frac{48\kappa}{5\sqrt{\pi}(\kappa+\eta)^2}p^{-3}.
			\end{equation}
			Summing up the estimates \eqref{eq:common-middle} and \eqref{secondpartest} finish the proof  with constant 
			\begin{equation*} 
				C_{\rm tail}={}\frac{7}{\kappa}+\frac{4e}{\sqrt{\pi}\kappa}+\frac{4\sqrt{2}}{\sqrt{\pi}(\kappa+\eta)}+\frac{48\kappa}{5\sqrt{\pi}(\kappa+\eta)^2}.
			\end{equation*}
		\end{proof}
	\end{appendices}

	\begingroup
    \expandafter\let\expandafter\i\csname OT1\string\i\endcsname

\endgroup
	
\end{document}